\documentclass[12pt]{article}
\usepackage[top=0.83in,bottom=0.83in,left=1in,right=1in]{geometry}
\usepackage[T1]{fontenc}
\usepackage{lmodern,microtype}
\usepackage{amsmath,amsthm,amssymb,mathtools}
\usepackage{enumitem,array}
\usepackage{needspace}
\setlist[enumerate]{topsep=3pt,itemsep=2pt,parsep=0pt,partopsep=0pt}
\usepackage{hyperref}
\hypersetup{colorlinks=true,linkcolor=blue,citecolor=blue,urlcolor=blue,
 pdftitle={Universality of Diagonal Quadratic Forms over Integral Matrix Rings},
 pdfauthor={Hongjian Li and Weilin Zhang},
 pdflang={en},bookmarksnumbered=true,bookmarksopen=true,
 bookmarksopenlevel=1,bookmarksdepth=2}
\allowdisplaybreaks
\numberwithin{equation}{section}
\newtheorem{theorem}{Theorem}[section]
\newtheorem{lemma}[theorem]{Lemma}
\newtheorem{proposition}[theorem]{Proposition}
\newtheorem{corollary}[theorem]{Corollary}
\newcommand{\cO}{\mathcal O}
\newcommand{\PP}{\mathbb P}
\newcommand{\ord}{\operatorname{ord}}
\newcommand{\F}{\mathbb F}
\newcommand{\Z}{\mathbb Z}
\newcommand{\Q}{\mathbb Q}
\newcommand{\tr}{\operatorname{tr}}
\newcommand{\rank}{\operatorname{rank}}
\newcommand{\SL}{\operatorname{SL}}
\newcommand{\diag}{\operatorname{diag}}
\newcommand{\im}{\operatorname{im}}

\newcommand{\ba}{\boldsymbol a}

\AtBeginDocument{%
  \setlength{\topsep}{5pt plus 2pt minus 2pt}%
  \setlength{\abovedisplayskip}{5.5pt plus 2pt minus 2pt}%
  \setlength{\belowdisplayskip}{5.5pt plus 2pt minus 2pt}%
  \setlength{\abovedisplayshortskip}{2pt plus 2pt}%
  \setlength{\belowdisplayshortskip}{4pt plus 2pt minus 1pt}}
\begin{document}
\title{Universality of Diagonal Quadratic Forms over Integral Matrix Rings}
\author{
Hongjian Li$^{1,}$\footnote{E-mail: lhj@gdufs.edu.cn. Supported by the Youth Fund Project for Humanities and Social Sciences Research of the Ministry of Education of China, entitled "Research on the Decidability of Matrix Diophantine Equations to Expand the Pool of Candidate Hard Problems for Post-Quantum Cryptography" (Grant No. 26YJCAQ005), and by the Projects of Guangdong University of Foreign Studies (Grant Nos. 2026XJJG050 and 2024RC063).}\quad
Weilin Zhang$^{2,}$\footnote{Corresponding author. E-mail: weilin@gzhu.edu.cn.}\\
{\small\it $^{1}$School of Mathematics and Statistics, Guangdong University of Foreign Studies,}\\
{\small\it Guangzhou 510006, Guangdong, P. R. China}\\
{\small\it $^{2}$School of Mathematics and Information Science, Guangzhou University,}\\
{\small\it Guangzhou 510006, Guangdong, P. R. China}
}
\date{}
\maketitle

\noindent\textbf{Abstract.}\quad
We determine when $\sum_{i=1}^\ell a_i X_i^2$, with $\ell\ge3$ and
$a_i\in\Z$, represents every integral matrix of order $n\ge2$.
For even $n$ this holds precisely when deleting any coefficient
leaves a tuple with gcd one and at least three of the original
coefficients are nonzero modulo four. For odd $n$ the same two
conditions are necessary and sufficient together with the following
requirement. For each $i<j$, $-a_i a_j$ must be a quadratic residue
modulo every odd prime $p$ for which $p^{r_n}$ divides all the other
coefficients, where $r_n=\lfloor(\sqrt{16n+1}+3)/4\rfloor$.
We prove sharpness by constructing operators on free modules and
comparing two filtrations of a module of truncated rows.
For each form satisfying the first two conditions, we determine the
least odd order $n\ge3$ in which it is universal. We also prove that integral
universality is equivalent to surjectivity modulo every prime power.



\section{Introduction}\label{sec:main}

Let $\ell\ge3$ and $\ba=(a_1,\ldots,a_\ell)\in\Z^\ell$. We call
$Q_{\ba}(X_1,\ldots,X_\ell)=\sum_{i=1}^{\ell}a_iX_i^2$
\emph{universal in order $n$}, and write $U_n(\ba)$, if every
matrix in $M_n(\Z)$ is a value of $Q_{\ba}$ on $M_n(\Z)^\ell$.
The matrices $X_i$ need not commute. We allow negative and zero
coefficients.

Vaserstein~\cite{Vaserstein1986} proved $U_n(1,1,1)$ for $n\ge2$,
and Lee~\cite[Theorem~2.1]{Lee2018} classified universal forms in order two.
Koo and Lee~\cite{KooLee2025} bounded the number of variables needed
in higher orders for pairwise coprime coefficients. Under this
coprimality hypothesis, four variables suffice for every $n\ge2$,
whereas three can fail in each order~\cite[Theorem~1.1]{LZFour}.

For $n\ge2$ put $r_n=\lfloor(\sqrt{16n+1}+3)/4\rfloor$, the least
positive integer $r$ with $2r^2+r>2n$. We use the Legendre symbol
$\bigl(\frac{\cdot}{p}\bigr)$ and set $\gcd(0,\ldots,0)=0$ and $v_p(0)=\infty$.

\Needspace{7\baselineskip}
Consider the following conditions on $\ba$.
\begin{enumerate}[label=\textup{(\Alph*)},leftmargin=2.7em,nosep,topsep=3pt]
\item For each $1\le i\le\ell$, we have $\gcd_{j\ne i}|a_j|=1$.
\item At least three coefficients are nonzero modulo $4$.
\item For every odd prime $p$ and every $1\le i<j\le\ell$,
\begin{equation}\label{main:divisibility}
 p^{r_n}\mid\gcd_{k\notin\{i,j\}}|a_k|
 \qquad\Longrightarrow\qquad
 \left(\frac{-a_i a_j}{p}\right)=1 .
\end{equation}
\end{enumerate}
By \cite[Theorem~1.1]{LZEven}, \textup{(A)} and \textup{(B)} characterize
universality in all even orders and, equivalently, in all sufficiently large
orders. We now classify the forms for each fixed order.

\Needspace{9\baselineskip}
\begin{theorem}\label{univ:classification}
Let $\ell\ge3$ and $\ba=(a_1,\ldots,a_\ell)\in\Z^\ell$.
For every integer $n\ge2$ we have
\[
 U_n(\ba)\quad\Longleftrightarrow\quad
 \begin{cases}
    \textup{(A) and (B)},      & 2\mid n,\\[2pt]
    \textup{(A), (B) and (C)}, & 2\nmid n.
 \end{cases}
\]
\end{theorem}

We next fix $\ba$ and determine the odd orders $n\ge3$
for which $Q_{\ba}$ is universal.
Assume \textup{(A)} and \textup{(B)}. At least two coefficients are units at
each prime, so the divisibility in \eqref{main:divisibility} forces $a_i,a_j$
to be the only units at $p$. Call an odd prime $p$ \emph{exceptional} if exactly
two coefficients $a_i,a_j$ are units at $p$ and $-a_i a_j$ is a nonsquare
modulo $p$. Each such $p$ divides a nonzero coefficient by \textup{(B)}.
Hence only finitely many occur and $e_p=\min_{k\notin\{i,j\}}v_p(a_k)$ is
finite for each. Thus \textup{(C)} means $e_p<r_n$ at every exceptional prime.

For each integer $e\ge1$ let $M_e$ be the least odd $m\ge3$ with $2m\ge2e^2+e$.
For odd $n\ge3$,
\begin{equation}\label{main:threshold}
 e<r_n\qquad\Longleftrightarrow\qquad
 2e^2+e\le2n\qquad\Longleftrightarrow\qquad n\ge M_e .
\end{equation}

\begin{corollary}\label{cor:least-odd}
Assume \textup{(A)} and \textup{(B)} and put
$e_*=\max(\{1\}\cup\{e_p:p\text{ exceptional}\})$.
The least odd order $n\ge3$ in which $Q_{\ba}$ is universal is
\[
 N_{\mathrm{odd}}(\ba)=M_{e_*}
   =2\left\lceil\frac{2e_*^2+e_*-2}{4}\right\rceil+1 .
\]
For every odd $n\ge3$, $U_n(\ba)$ holds if and only if $n\ge N_{\mathrm{odd}}(\ba)$.
\end{corollary}

\begin{corollary}\label{cor:local-global}
For $\ell\ge3$, $\ba\in\Z^\ell$ and $n\ge2$, the following are equivalent.
\begin{enumerate}[label=\textup{(\roman*)},leftmargin=2.7em,nosep,topsep=3pt]
\item $U_n(\ba)$ holds.
\item $Q_{\ba}$ is surjective on $M_n(\Z/M\Z)$ for every integer $M\ge2$.
\item $Q_{\ba}$ is surjective on $M_n(\Z/p^e\Z)$ for every prime $p$ and every integer $e\ge1$.
\end{enumerate}
\end{corollary}

For the ternary form $Q_{a,b,c}=Q_{(a,b,c)}$, conditions
\textup{(A)} and \textup{(B)} reduce to
\begin{equation}\label{gn:C0}
 \gcd(a,b)=\gcd(b,c)=\gcd(c,a)=1,\qquad 4\nmid abc.
\end{equation}
Indeed, pairwise coprimality allows at most one even coefficient.
Condition \textup{(C)} then asks that $-ab$ be a square modulo each
odd prime $p$ with $p^{r_n}\mid c$, and likewise for cyclic permutations.

\Needspace{5\baselineskip}
Write $J_d=\sum_{i<d}E_{i+1,i}$ in terms of the matrix units.
We distinguish a block $X_{12}$ from an entry $X_{i,j}$.
A basis $S$ gives $S^{-1}AS$. We write $\Z_p$ for the $p$-adic integers.
A bar denotes reduction unless specified otherwise, and $\bar k$ denotes an algebraic closure of $k$.
A primitive vector has entries generating the unit ideal, and a primitive
tuple of forms has gcd one. We call the input matrices \emph{sources} and
the value of a binary form its \emph{norm}.

\medskip
Section~\ref{sec:reduction} reduces sufficiency in odd order to
binary equations at odd primes. The key case is $X^2+tY^2$ with
$-t$ nonsquare modulo $p$ and $e\ge2$. Section~\ref{univ:finish}
represents every scalar $bI$ with $b\in p\Z_p$ modulo $p^e$ in
order $M_e$. Section~\ref{sec:zeros} extends this construction to
all targets divisible by $p$ in every odd order $n\ge M_e$.
Conversely, Sections~\ref{ob:sec} and~\ref{sharp:sec} show that
representing $pI$ alone forces $n\ge M_e$ in odd order.
Subsection~\ref{sec:end} proves the theorem and both corollaries.

\Needspace{7\baselineskip}
\section{Reduction to a local problem in odd order}\label{sec:reduction}
\subsection{A ternary reduction preserving condition \textup{(C)}}

\begin{lemma}\label{lem:squarefree-in-class}
Let $q$ be an integral-valued quadratic form on a lattice $L$ of rank
at least two, nondegenerate over $\Q$, with content (gcd of values)
one. If $M>0$ is even and $x_0\in L$ satisfies $\gcd(q(x_0),M)=1$, then $x_0+ML$
contains a vector of nonzero squarefree norm, possibly negative.
\end{lemma}
\begin{proof}
Take $z\in ML$ of nonzero norm. By content one and the Chinese
remainder theorem (CRT), choose $w\in x_0+ML$ with norm prime to
$2q(z)$. The mixed coefficients are integral by polarization.
We may arrange that $f(T)=q(w+Tz)$ has discriminant $\Delta\ne0$.
As a polynomial in $w$, $\Delta$ restricts to $-4q(z)q(w)$ on $z^\perp$,
a nonzero polynomial by nondegeneracy. A full lattice coset is Zariski dense by the univariate root bound.

Let $P$ be the product of primes dividing $6q(z)\Delta$. Choose
$T_0=0$ at primes of $2q(z)$ and avoid the at most two roots at
the other primes of $P$. Then $g(T)=f(T_0+PT)$ is prime to $P$.
Elsewhere its roots are simple and lift uniquely modulo prime squares.
For $1\le T\le B$ we have $0<|g(T)|\le C^2B^2$, so at most
$2\sum_{5\le p\le CB}(B/p^2+1)\le B/2+2\pi(CB)$ choices fail, using $\sum_{j\ge5}j^{-2}\le1/4$.
Here $\pi(x)=o(x)$ since the upper density of primes is at most
$\prod_{p\le y}(1-1/p)\le(\sum_{j\le y}1/j)^{-1}$ for each $y$,
by counting reduced residue classes and expanding the reciprocal product.
\end{proof}

The next refinement of \cite[Proposition~2.2]{LZEven} preserves
the data needed for \textup{(C)}.
\begin{corollary}\label{cor:reduction}
Under \textup{(A)} and \textup{(B)}, an integral linear substitution in $Q_{\ba}$
gives $Q_{a,b,c}$ satisfying \eqref{gn:C0}, with $abc\ne0$ and $a,b$ odd.
Put $h=\gcd_{i<j<l}|a_i a_j a_l|$. At any odd prime $p$,
$p^2\mid abc$ if and only if $p^2\mid h$. In this case
$v_p(abc)=v_p(h)$ and the two unit coefficients have the same
product square class modulo $p$ in both tuples.
\end{corollary}
\begin{proof}
Delete zeros. At each prime the two smallest valuations are zero,
so $v_p(h)$ is the third smallest and $4\nmid h$. Choose $a_1,a_2$
odd and $a_3$ odd if possible, otherwise $a_3\equiv2\bmod4$.
For three coefficients we are done. For $r\ge4$ remaining coefficients
put $D_*=\prod a_i$, $B(x,y)=\sum a_ix_iy_i$, $q(x)=B(x,x)$.
As in \cite[(2.1)]{LZEven}, orthogonal vectors $v_j$ give the
substitution with weights $q(v_j)$ since $B(v_j,v_l)$ is the
coefficient of $X_jX_l+X_lX_j$ for $j\ne l$.

After choosing $k=1$ or $2$ orthogonal vectors $v_i\equiv e_i\bmod2$
with pairwise coprime norms $A_i$ prime to $2D_*$, let $L_k$ be
their perpendicular lattice. It is nondegenerate. We claim that
the contents on $L_1,L_2$ are $1,h$, respectively.
By the direct summand argument in \cite[proof of Proposition~2.2]{LZEven},
$L_k$ has dimension $r-k$ after reduction at any prime.
At two its image is $x_1=\cdots=x_k=0$. A lift of $e_{k+1}$
has norm $a_{k+1}\bmod4$, odd except when $k=2$ and only two
weights are odd, in which case the content has valuation one.
For odd $p$ dividing a chosen norm the hyperplane argument there
gives rank at least $r-k-1>0$. Otherwise splitting off the
$k$ unit lines leaves rank $\#\{i:p\nmid a_i\}-k$.
Positive rank gives a unit norm by polarization.

It remains to consider $k=2$ with exactly two units $a_i,a_j$.
The projection of $v_1,v_2$ onto these coordinates has determinant
$D$ with $A_1A_2\equiv a_i a_jD^2\ne0\bmod p$.
For $s=v_p(h)$ the orthogonality conditions therefore force
$x_i=x_j=0\bmod p^s$ on $L_2$. All norms are divisible by $p^s$.
If $v_p(a_l)=s$, the vector
$z=A_1A_2e_l-A_2 B(v_1,e_l)v_1-A_1 B(v_2,e_l)v_2$
lies in $L_2$ and $q(z)\equiv(A_1A_2)^2a_l\bmod p^{2s}$,
proving exactness.

Apply Lemma~\ref{lem:squarefree-in-class} successively with
\[
 (q,2|D_*|),\qquad(q|_{L_1},2|A_1D_*|),\qquad
 (q|_{L_2}/h,2|A_1A_2h|).
\]
Combine unit values at primes of each modulus by CRT, prescribing
$e_i\bmod2$ at steps $i=1,2$. The weights $A_1,A_2,hT$ with $T$ squarefree and prime
to $2A_1A_2h$ now suffice since $h\mid D_*$.
\end{proof}
Since $r_n\ge2$, the primes with $p^{r_n}\mid h$ are exactly those
with $p^{r_n}\mid abc$. Only these primes require a test in
\eqref{main:divisibility}, and the two Legendre symbols agree.

\subsection{The binary equations}
Let $n=2m+1\ge3$. For blocks of sizes $m+1,m$ put
\[
 E=E_m=\binom{I_m}{0},\quad F=F_m=\binom{0}{I_m},\qquad
 \rho(X)=(X_{m+1,1},\ldots,X_{m+1,m}).
\]
A basis giving $X_{12}=E$, $Y_{12}=F$ is a \emph{frame} for $(X,Y)$.
Let $p$ be an odd prime, $e\ge1$, $R_e=\Z/p^e\Z$ and $k=\F_p$.
As in \cite[(4.5)]{LZEven}, a \emph{controlled binary representation}
of $A\in M_n(R_e)$ with weights $u,v\in R_e^\times$ consists of $X,Y,S$ with
\begin{equation}\label{eq:controlled}
 uX^2+vY^2=S^{-1}AS,\quad X_{12}=E_m,\quad Y_{12}=F_m,
 \quad \rho(X)\text{ primitive},\quad S\in\SL_n(R_e).
\end{equation}
Over a field a \emph{prepared pair} allows any invertible $S$.

Fix a triple $a,b,c$ satisfying \eqref{gn:C0} with $a,b$ odd.
For odd $p\mid abc$ put $e=v_p(abc)$. In $R_e$ use the two units
from \cite[(4.6)]{LZEven}, namely
\begin{equation}\label{eq:binary-weights}
 (u,v)=
 \begin{cases}
 (a,b) & p\mid c,\\
 (a,ca^2)&p\mid b,\\
 (cb^2,b)&p\mid a.
 \end{cases}
\end{equation}
Thus $uv$ has the square class of the product of the two surviving
weights. We extend two results of \cite{LZEven} to the smallest odd order.

\begin{proposition}\label{local-reduction}
Let $n\ge3$ be odd and assume \eqref{gn:C0} with $a,b$ odd.
If $A\in M_n(\Z)$ admits \eqref{eq:controlled} at every odd
$p\mid abc$ with $e=v_p(abc)$ and weights \eqref{eq:binary-weights}, then
$Q_{a,b,c}$ represents $A$ over $\Z$.
\end{proposition}
\begin{proof}
For $n\ge5$ this is \cite[Proposition~4.8]{LZEven}.
It remains to treat $n=3$. Write $E=e_1,F=e_2$ in the upper
plane, $\eta=abc$, $N=2|\eta|$, $\Gamma=bE+aF$. Following
\cite[(4.2)]{LZEven}, we seek a representation modulo $N$ with
\[
 X_i=\begin{pmatrix}H_i&V_i\\ W_i&K_i\end{pmatrix},\qquad
 (V_1,V_2,V_3)=(E,F,\Gamma),\qquad (H_1)_{2,1}\in(\Z/N\Z)^\times,
\]
\begin{equation}\label{eq:paired-relations}
 bH_1+aH_2-H_3=\sigma I_2,\qquad bK_1+aK_2-K_3=1-\sigma .
\end{equation}
Here $K_i$ are scalars and the two relations impose no condition
on the rows $W_i$. At odd prime powers the substitutions of
\cite[(4.6)]{LZEven} for the weights \eqref{eq:binary-weights}
give precisely these conditions with $\sigma=0$, also when $m=1$.

\smallskip\noindent\emph{Preparation at two.}
The proof of \cite[Lemma~4.4]{LZEven} works for $m=1$.
For odd $c$ its choice $H_1=E_{21}$ gives the unit entry modulo two.
For even $c$ the correction to $H_2$ simply has one zero column and
one error column, and increasing $\sigma$ by one still changes the
trace difference by two modulo four. This requires a pair over $\F_2$
with corners $E,F$ and $X_{2,1}=1$. The squarefree case is
\cite[Lemma~4.5]{LZEven}. Otherwise the characteristic polynomial
is $(T-\lambda)(T-d)^2$ with $\lambda,d\in\F_2$. In a suitable basis
we may take
\[
 A_0=\begin{pmatrix}\lambda&h&z\\0&d&z\\0&0&d\end{pmatrix},
 \quad X=\begin{pmatrix}\lambda+1&1&0\\0&0&1\\0&d&z\end{pmatrix},
 \quad Y=\begin{pmatrix}1&h+\lambda+1+d&1\\0&0&0\\0&d&z\end{pmatrix}.
\]
Indeed for $\lambda\ne d$ take the direct sum with the Jordan
form at $d$ and add $z$ times the first vector to the last.
For $\lambda=d$ the choices $(h,z)=(0,0),(1,0),(1,1)$ give the
three Jordan types. Direct squaring gives $A_0=X^2+Y^2$, with
the required entries in the frame $(e_2,e_1;e_3)$.
Lift the determinant-one bases simultaneously by
\cite[Lemma~5.5]{LZFour} and combine the data modulo $N$ by the
Chinese remainder theorem. Continue in this integral basis.

\smallskip\noindent\emph{The integral lift.}
The primitive row in \cite[Proposition~4.3]{LZEven} now has length
one and need not lift to a primitive integral row. We use two trace
corrections instead. Put
\[
 \alpha=a+cb^2,\quad \beta=b+ca^2,\quad
 d=\alpha\beta-\eta^2,\quad
 V=\binom\alpha\eta,\quad U=\binom\eta\beta,\quad w=(\beta,-\eta).
\]
As in that proof, $d=ab+c(a^3+b^3)$ is odd and $\gcd(d\beta,\eta)=1$. Thus we may lift
$\sigma$ with $\sigma\equiv0\pmod{|d|}$. Lift $K_1,K_2,W_i$ freely,
keep the corners and define $H_3,K_3$ by \eqref{eq:paired-relations}.
The upper-right equation is
\[
 H_1V+H_2U=S,\qquad S=A_{12}+c\Gamma-VK_1-UK_2 .
\]
For any lift of $H_1$ this can be solved without changing $H_2$
modulo $N$, since $U$ is primitive and thus has an integral left inverse.

If $\beta=0$, then $|\eta|=1$ by coprimality, so $N=2$ and we
lift $x=(H_1)_{2,1}$ to $1$. Otherwise choose the lift of $x$
coprime to $d\beta$ by the Chinese remainder theorem, since $x$
is already a unit modulo $N$. Put
\[
 y=w(\beta S-dH_1E).
\]
The coefficient of $(H_1)_{1,1}$ is $-d\beta$. Vary this entry
by multiples of $N$ to make $\gcd(x,y)=1$, since $Nd\beta$
is a unit at each prime of $x$. Now solve for $H_2$. Since
$\beta V-\eta U=dE$, we have $y=w(\eta H_1+\beta H_2)U$
for every such solution.

Write $(a_1,a_2,a_3)=(a,b,c)$,
$g=\sum a_i(\tr H_i^2-K_i^2)$ and $\tau=\tr A_{11}-A_{22}$.
Use the scalar shifts of \cite[proof of Proposition~4.3]{LZEven},
adding $2\eta k\gamma_i I_2$ to $H_i$ and subtracting $2\eta k\gamma_i$
from $K_i$, where $\gamma=(b^2c,a^2c,-ab)$. They replace $\sigma$
by $\sigma+2\eta kd$, preserve the upper-right block and $x,y$
since $wU=0$, and increment $g$ by
$4\eta^2k(1+\sigma)+4\eta^3dk^2\equiv4\eta^2k\bmod |d|$.
Since $\gcd(2\eta,d)=1$, choose $k$ so $g\equiv\tau\bmod |d|$.
The prepared residues still give $g\equiv\tau\bmod N$ by cyclicity
of trace, so $(\tau-g)/(2d)\in\eta\Z$. By B\'ezout choose $l,s\in\eta\Z$ with
$lx+sy=(\tau-g)/(2d)$. Put $J=EF^t$ and $D=Uw$.
Successively add to $(H_1,H_2,H_3)$
\[
 l(\beta J,-\eta J,b^2J),\qquad ds(0,D,aD).
\]
Both preserve the paired relation and the upper-right equation
since $b\beta-a\eta=b^2$, $\beta V-\eta U=dE$, $JE=DU=0$.
For the first change, $J^2=0$ and
$a\beta H_1-b\eta H_2+cb^2H_3=dH_1-cb^2\sigma I_2$.
Thus $\tr J=0$ and $\tr(H_1J)=x$ give the increment $2ldx$ in $g$.
This change fixes $\eta H_1+\beta H_2$. Since $D^2=0$ and
$\tr D=0$, the second increment is
$2ds\tr((\eta H_1+\beta H_2-ac\sigma I_2)D)=2dsy$.
Now $g=\tau$ and the residues modulo $|\eta|$ are unchanged.
Apply \cite[Lemma~4.2]{LZEven} to correct the remaining blocks.
Here $\gamma$ is primitive by pairwise coprimality, and the rectangular
isomorphism used there simply stacks two rows and takes the trace
of the resulting square matrix. Undo the basis change.
\end{proof}

\subsection{Local cases outside the nonsplit obstruction}
\begin{lemma}\label{local:easy}
Let $p$ be an odd prime, $e\ge1$, $n\ge3$ odd and $u,v\in R_e^\times$.
A matrix $A\in M_n(R_e)$ admits \eqref{eq:controlled}
if $\bar A\ne0$, if $e=1$, or if $-uv$ is square modulo $p$.
\end{lemma}
\begin{proof}
Suppose first that $\bar A\ne0$. For $n\ge5$ apply
\cite[Proposition~5.13]{LZEven}.
For $n=3$ put $C=\bar A\ne0$ and $(a,b)=(\bar u,\bar v)$.
Call a pair regular if the differential of $aX^2+bY^2$ is onto.
By \cite[Lemma~5.1]{LZEven} it suffices,
for every $\delta\in k^\times$, to represent $C$ in a frame of
determinant $\delta(1+\epsilon)$ over $k[\epsilon]/(\epsilon^2)$,
with regular residue pair, nonzero row and $Y+yI$ invertible for
some fixed $y\in k^\times$. The lifting argument there uses
only the corner map \cite[(5.2)]{LZEven}, valid also for $m=1$,
and the indicated variation of determinant. For an irreducible
cubic, \cite[Proposition~5.9]{LZEven} supplies a regular prepared
pair, and the simple summand clause of \cite[Lemma~5.1]{LZEven}
gives the variation.

For the other cubic types we specialize the line extension
in the proof of \cite[Proposition~5.13]{LZEven}. The matrix $C$ is similar to
$\left(\begin{smallmatrix}\lambda&(h,0)\\0&B\end{smallmatrix}\right)$
for a plane $B$. Take $h=0$ for a direct sum. For a single Jordan
block take $h=1$, $B=\lambda I+E_{12}$. These exhaust the possibilities
by elementary divisors. In the direct sum choose a line with
nonzero eigenvalue whenever one splits off, so if $\lambda=0$ the plane is invertible or
nonzero nilpotent. Indeed a singular plane with nonzero trace
would split off a nonzero eigenline. Write $ax_0^2+bz_0^2=\lambda$, taking $(0,0)$
for zero. Such a pair exists since the two sets of values of $ax^2$
and $\lambda-bz^2$ each have size $(p+1)/2$. Fix $y\ne0,-z_0$.

Apply \cite[Lemma~5.12]{LZEven} with $r=0,d=1$, scaling the line
basis by a unit $u_0$ of the dual numbers. In the plane write
$B=\left(\begin{smallmatrix}c&s\\z&c\end{smallmatrix}\right)$
with $s=1$ for a nonscalar plane, using the basis there.
This is already the given basis in the single Jordan block case.
With $x=s/(2a)$, $T=(c-by^2)/a-x^2$ and $\xi=(z-2axT)/(2by)$,
the plane sources and mixed rows are
\[
 P=\begin{pmatrix}x&1\\ T&x\end{pmatrix},\qquad
 Q=\begin{pmatrix}y&0\\ \xi&y\end{pmatrix},\qquad (R,0),\ (S,1).
\]
Indeed $aP^2+bQ^2=B$, and the mixed target $(h/u_0,0)$ requires
$R=-(b/a)(z_0+y)$ and
$(z_0+y)S=(x_0+x)(z_0+y)+h/(bu_0)-\xi$.
Thus $S$ exists. With scaled line basis $e$ and plane basis $f,g$,
the order $(f,e\,;g)$ gives corners $E,F$ and $\rho(X)=(R)\ne0$.
Also $Y+yI$ is invertible since $z_0+y$ and $2y$ are units.
The frame determinant is a fixed nonzero multiple of $u_0$, so
we can realize every $\delta(1+\epsilon)$. If $\lambda\ne0$ the line
pair is regular, and regularity persists by the cited lemma.

For $\lambda=0$ suppose regularity fails over $k$. By
\cite[Lemma~5.11]{LZEven} the two mixed rows are $wP,wQ$ for
a common row $w$, where $P,Q$ are the plane sources. Thus
$wB=(h/\bar u_0,0)$. For a single Jordan block this is impossible
since the first column of $B$ vanishes. For a direct sum,
$wB=0$ and $wQ=(S,1)$, so $w\ne0$ and $B$ must be nonzero
nilpotent. In the basis of \cite[Lemma~5.12]{LZEven},
$B=E_{12}$, so $w=(0,w_2)$. The last entry of $wP=(R,0)$
is $w_2/(2a)$, forcing $w=0$, a contradiction. This proves regularity and
hence the lift.

Now let $\bar A=0$. If $e=1$, divide by $u$ and use
\cite[Proposition~6.3]{LZEven}, whose bound is $n>1$ in this case.
Otherwise assume $-uv$ is square modulo $p$ and take $i\in k$
with $i^2=-\bar u/\bar v$. Over $k$ set $J=J_{m+1}$ and
\[
 P=(I+i^{-1}J)(I-i^{-1}J)^{-1},\quad
 X=\begin{pmatrix}P&E\\0&-I\end{pmatrix},\quad
 Y=\begin{pmatrix}iP&F\\0&iI\end{pmatrix}.
\]
As $JE=F$, $(P-I)E=i^{-1}(P+I)F$, so $Y^2=i^2X^2$.
The last entry of $\rho(X)$ is $2/i$. Since $Y-iI$ is
nilpotent, $K\mapsto YK+KY$ is invertible, being $2iI$ plus
a sum of commuting nilpotents. Thus the differential is onto.
The scalar target $0$ has a line summand and $Y+iI$ is
invertible. Apply \cite[Lemma~5.1]{LZEven} with $y=i$ to
lift to $A$ at the prescribed weights.
\end{proof}

\Needspace{7\baselineskip}
\section{Scalar solutions at the threshold}\label{univ:finish}
The remaining local problem concerns divisible targets for a
nonsplit form. In \cite[Section~6]{LZEven} the scalar construction
used a module of rank $q(2q-1)$ with $q=p^{e-1}$. Here the rank
will be $M_e$ for $e\ge2$, independent of $p$. We first give a
criterion for freeness and then construct a column satisfying it.

Fix an odd prime $p$, an integer $e\ge2$ and a unit $\Delta\in\Z_p^\times$
with $\delta=\Delta\bmod p$ nonsquare. Take $s\in pR_e$, where $R_e=\Z/p^e\Z$.
We seek a free $R_e$-module on which two operators satisfy
$A^2-\Delta^{-1}B^2=2sI$. We will control the ranks of
all their nontrivial linear combinations modulo $p$.

\subsection{The two-generator algebra}\label{co:all}
Let $\mathcal R$ be the completion of
$R_e\langle A,B\rangle/(B^2-\Delta(A^2-2s))$ at $(p,A,B)$. Put
\[
 C=A^2,\quad c=C-s,\quad U=AB,\quad V=BA,\quad D=U+V,\quad G=U-V .
\]
Both $C$ and $D$ commute with $A,B$ since each square commutes
with both letters. The algebra is free on $1,A,B,AB$ over
$R_e[[C,D]]$. Indeed, first use central indeterminates $C,D$
and reduce $AA=C$, $BB=\Delta(C-2s)$, $BA=D-AB$.
Each step decreases the pair (word length, number of inversions)
in lexicographic order.
The only overlaps $AAA,BBB,BAA,BBA$ reduce in either order to
$CA,\Delta(C-2s)B,CB,\Delta(C-2s)A$, respectively.
Thus every word has a unique normal form. The presentations
are inverse by definition of $C,D$, and
$(p,A,B)^3\subset(p,C,D)\subset(p,A,B)$ gives the same completion.
In particular $\operatorname{ann}_{\mathcal R}(p^i)=p^{e-i}\mathcal R$
for $0\le i<e$. We will also use the polynomial normal form
over a discrete valuation ring, with the same reductions.

Let $\#$ negate both letters and reverse products, and let
$\dagger$ combine $\#$ with transpose. Even elements are linear
combinations of $1,G$ over $R_e[[C,D]]$, and odd elements of $A,B$.
The even part is commutative, $UV=\Delta(c^2-s^2)$, and $G^\#=-G$.
For $f$ even and $h$ odd, $h^\#=-h$ and $hf=f^\# h$, since $G$
anticommutes with the letters. Thus for $Q=\diag(1,-\Delta)$ and
$N(l)=l^\dagger Ql$ the mixed terms for columns of opposite
parities vanish. For an even column $l$ direct multiplication gives
\[
 M_l=\begin{pmatrix}l_1&\Delta l_2^\#\\l_2&l_1^\#\end{pmatrix},
 \qquad M_l^\dagger Q M_l=N(l)Q.
\]
Put $k=\F_p$, $\delta=\Delta\bmod p$. We identify the associated graded algebra
$\operatorname{gr}_{(A,B)}(\mathcal R/p\mathcal R)$ with binary forms in $u,v$, via $A=u$, $B=v$,
using the product on homogeneous forms
\[
 f\star g=f\,(g\circ\tau^{\deg f}),\qquad
 \tau(u,v)=(v,\delta u).
\]
This product is associative by the degree rule. It gives
$B^2=\delta A^2$, and the words of degree $i$ give all
$i+1$ monomials up to nonzero factors since each position allows
either variable. This is the full dimension by the normal form.
The completion corresponds to series. Here $C=uv$,
$U=\delta u^2$, $V=v^2$ and $\tau^2=\delta\,\mathrm{id}$.
Products of forms will be ordinary unless a star is shown.

\subsection{Length and freeness}
\begin{lemma}\label{lem:free-quotient}
Let $a$ be positive and odd, $e\ge2a$. Suppose $r=(r^{(1)},r^{(2)})^{\mathsf T}\in\mathcal R^2$
has $N(r)=0$, and its reduction starts in degree $e$ with
terms $LP+H$, where $P=(P_1,P_2)^{\mathsf T}$ consists of
coprime forms of degree $a$, $L\ne0$ has degree $e-a$, and
$H$ has degree $e+1$. If
\[
 w=(P_2\circ\tau,-P_1\circ\tau),\qquad
                 g=w\star H,\qquad \gcd(g,L)=1,
\]
then the quotient by the left ideal generated by $r^{(1)},r^{(2)}$
is free over $R_e$ of rank $e^2+e-a$.
Its residue module $M$ is generated by the class of $1$, is jointly
nilpotent under the two letters (all sufficiently long words act as zero),
and satisfies
\begin{equation}\label{rank:sharp}
 \dim_k M/(AM+BM)=1,\qquad
\dim_{\bar k}\bar M/Z\bar M\le e+a ,
\end{equation}
where $\bar M=M\otimes_k\bar k$ and $Z$ is any nonzero linear form
in $A,B$ over $\bar k$.
\end{lemma}
\begin{proof}
First work modulo $p$. For a nonzero row $Y$ of initial
degree $j$, suppose $Y\star\bar r$ vanishes through degree
$j+e+1$. In degree $j+e$, coprimality gives $j\ge a$
and $Y_j=z\star w$ with $\deg z=t=j-a$. Indeed the
ordinary syzygy on $P\circ\tau^j$ is generated by the
row obtained by interchanging its entries and negating one,
and $\tau^{t+1}$ differs from $\tau^j$ only by a scalar.
In the next degree
\[
             z\star g+Y_{j+1}\star(LP)=0.
\]
Since $j+1-t=a+1$ is even, the second term is divisible by
$L\circ\tau^t$. It follows that $L\circ\tau^t\mid z$ and
$t\ge e-a$.

Apply this argument to the exact relation $\bar r^\dagger\bar Q$,
whose initial degree is $e$ since $\#$ preserves degree.
Its initial row is $z_0\star w$ with $z_0$ proportional to
$L\circ\tau^{e-a}$ by equality of degrees. Thus $z$ is a left
star multiple of $z_0$, since $z_0\circ\tau^{t-(e-a)}$ is
proportional to $L\circ\tau^t$. Subtract the corresponding left
multiple of $\bar r^\dagger\bar Q$ from $Y$. This raises its order
without changing the value. For an exact relation the successive
multipliers have strictly increasing degrees, so their sum
converges. Every residue relation therefore lifts by lifting this
sum and multiplying by $r^\dagger Q$, since $r^\dagger Qr=0$.

For a nonzero value this procedure must stop, as $j$ increases.
The lowest term is then $Y_j\star(LP)$ in degree $j+e$, or
$z\star g+Y_{j+1}\star(LP)$ in degree $j+e+1$. Thus the graded
left ideal of lowest terms is generated by $LP_1,LP_2,g$.
All three occur, the last by multiplying by $w$.
In degree $d\ge e$, composition by $\tau^{-(d-e)}$ takes
the spaces of left multiples to ordinary ones, since
$\deg g-e=a+1$ is even. The graded quotient has the Hilbert
series of the ordinary quotient by $I_0=(LP_1,LP_2,g)$.
For coprime binary forms of degrees $u,v$, their mutual
syzygy gives quotient series
$H_{u,v}(z)=(1-z^u)(1-z^v)/(1-z)^2$, of degree $u+v-2$.
Thus $g\in(P_1,P_2)$ since $\deg g=e+a+1>2a-2$, and
$I_0:L=(P_1,P_2)$ by $\gcd(L,g)=1$. Splitting off multiples
of $L$ gives the series
\[
 H_{e-a,e+a+1}(z)+z^{e-a}H_{a,a}(z)
\]
of degree $2e-1$ and value $(e-a)(e+a+1)+a^2=e^2+e-a$ at one.
The same length holds in the completion. Indeed successive
cancellation of lowest terms in degrees at least $2e$ uses
coefficients of increasing order, so every series starting there
lies in the ideal. This gives joint nilpotence. Since every nonconstant word starts
with one of the two letters, the degree-zero piece gives the
first claim of \eqref{rank:sharp}.

Over $\bar k$, first quotient the residue algebra by the right
ideal generated by $Z$. One coordinate remains in each degree,
evaluation at the zero $P_*$ of $Z$ on $\PP^1$, since
$Z\star f=Z(f\circ\tau)$. To obtain $\bar M/Z\bar M$ further
quotient as vector spaces by the image of the left ideal.
All degrees $d\ge e+a+1$ are eliminated by lowest terms,
since all three generators occur with the same substitution
up to scalar and have no common zero. If $L(P_*)$ or
$L(\tau P_*)$ is nonzero, the relations or their linear left
multiples also eliminate degree $e$ or $e+1$, respectively.
Otherwise $g(\tau P_*)\ne0$ gives $H(P_*)\ne0$ since $\tau^2$
is scalar. The degree-$e$ terms vanish at $P_*$, so one relation
eliminates degree $e+1$. This proves \eqref{rank:sharp}.

Finally put $I=\mathcal R r^{(1)}+\mathcal R r^{(2)}$. If $p^i V=Yr$
for $0<i<e$, subtract a lift of the exact residue relation
$\bar Y$ to write $p^i V=pY'r$. Thus
$p^{i-1}V-Y'r=p^{e-1}W$ by the annihilator formula. Induction
on $i$ applied to $p^{i-1}(V-p^{e-i}W)=Y'r$ gives
$V\in I+p^{e-i}\mathcal R$, the case $i=0$ being immediate.
Lifts of a residue basis generate since $p^e=0$. A nonzero
dependence with minimum valuation $i<e$, divided by $p^i$
as above and reduced, would contradict residue independence.
\end{proof}

When $H=P'L'$ with $\deg P'=a$, the coprimality test reads
\begin{equation}\label{univ:gcd}
                 \gcd(L\circ\tau,L'\det(P,P'))=1 ,
\end{equation}
since $g$ is proportional to $(L'\det(P,P'))\circ\tau$.
Extending scalars and making a common invertible constant change
of output coordinates preserve the gcd of the degree-$e$ entries,
which recovers $L$ and hence $P$ up to scalar. Since
$L'\det(P,P')=\det(P,H)$, the test depends only on $L,P,H$
and is unchanged by these operations. The factorization of $H$
need not descend to the ground field.

\subsection{Polynomial norm identities}\label{ng:sec}
To construct a column satisfying \eqref{univ:gcd}, first treat
$s$ as an indeterminate. Let $\mathcal O=\Z_p[\theta]$ with
$\theta^2=\Delta$. In the polynomial identities a bar denotes
the involution of $\mathcal O[x,y,s]$ sending $\theta$ to
$-\theta$, interchanging $x,y$ and fixing $s$. All three
variables have degree one. Set $v=xy$, $J=v-s^2$. A monic polynomial
$P(u)\in\Z_p[u]$ of degree $h$ is \emph{represented} by forms
$f,g$ of degrees $h,h-1$ if
\begin{equation}\label{ng:repr}
 f\bar f-Jg\bar g=J^hP(v/J),\qquad f\equiv x^h\pmod J .
\end{equation}
The zero form is allowed in any degree, including $-1$.

\begin{lemma}\label{ng:odd}
For $R\in\Z_p[u]$, a representation of $P$ gives representations of
\[
 \begin{array}{ll}
 P^2+\Delta(u-1)R^2,& \deg R\le h-1,\\
 (u+\mu)P^2-\Delta\mu R^2,&\deg R\le h,\quad
 \mu=-\lambda\bar\lambda,\quad\lambda\in\mathcal O^\times .
 \end{array}
\]
\end{lemma}
\begin{proof}
Set $\xi=\lambda/\bar\lambda$ in the odd case and use the data
\[
 \begin{array}{c|ccc}
 & D & \varepsilon & W\\ \hline
 \text{even}&\begin{pmatrix}1&0\\0&J\end{pmatrix}
 &1&\theta s J^{h-1}R(v/J)\\[2pt]
 \text{odd}&\begin{pmatrix}x&\lambda J\\\lambda J&\xi Jy\end{pmatrix}
 &\xi&\theta\lambda J^h R(v/J).
 \end{array}
\]
For $h=0$ take $W=0$ in the even row. With
$T=\left(\begin{smallmatrix}f&J\bar g\\g&\bar f\end{smallmatrix}\right)$
multiplication gives
\[
 T^{\mathsf T}DT=
 \begin{pmatrix}F&JH_*\\JH_*&\varepsilon J\bar F\end{pmatrix},
 \qquad H_*=\varepsilon\bar H_*,\qquad W=-\varepsilon\bar W .
\]
Thus determinants give
\[
 F\bar F-J(H_*+W)\overline{(H_*+W)}
  =\frac{\det D}{\varepsilon J}\,(f\bar f-Jg\bar g)^2-JW\bar W .
\]
Here the prefactor is $1$ or $v+\mu J$ respectively. Using
$s^2=v-J$ gives the claimed homogenizations. The first entry
is $f^2$ or $xf^2$ modulo $J$, as required.
\end{proof}

\begin{proposition}\label{allodd:half}
Let $b=\Delta w^2$ with $w\in\Z_p^\times$. Write
$X^2=u-1+b$, $Y^2=b$, $U=X+Y$, $V=X-Y$. For every $m\ge0$,
\begin{equation}\label{allodd:P}
 P_m=\frac{U^{2m+1}+V^{2m+1}}{U+V}
\end{equation}
is monic of degree $m$ in $u$ and has a representation \eqref{ng:repr}.
\end{proposition}
\begin{proof}
The quotient in \eqref{allodd:P} is polynomial before substitution.
Binomial expansion gives the degree and leading term. Likewise
$L_j=(U^{2j}-V^{2j})/(U^2-V^2)$ is symmetric of degree $j-1$
in $U^2,V^2$. Their sum is $2(u-1)+4b$ and product $(u-1)^2$,
so $L_j\in\Z_p[u]$ has degree at most $j-1$. We have
\begin{equation}\label{allodd:rec}
 \begin{aligned}
 P_{2h}&=P_h^2+4b(u-1)L_h^2 &&(h\ge1),\\
 P_{2h+1}&=(u-1)P_h^2+4bL_{h+1}^2 &&(h\ge0).
 \end{aligned}
\end{equation}
Indeed, multiply $P_{2h}-P_h^2$ and $P_{2h+1}-(u-1)P_h^2$ by $(U+V)^2$
to get $UV(U^{2h}-V^{2h})^2$ and $(U^{2h+2}-V^{2h+2})^2$,
respectively. Now $UV=u-1$ and $(U-V)^2=4b$.
Starting with $(1,0)$ for $P_0$, apply Lemma~\ref{ng:odd}
with $R=2wL_h$ on the first line and $R=2wL_{h+1}$, $\lambda=1$
on the second line of \eqref{allodd:rec}.
\end{proof}

\subsection{Two polynomial pairs with common factors}
Use subscript $0$ for reduction modulo $p$ followed by $s=0$.
Here and in the factorization below $A,B,C,D$ denote binary forms.

\begin{lemma}\label{univ:twin}
For $q=2m+1>0$ there are two choices of data as follows.
Each consists of a norm-one unit $\alpha\in\mathcal O^\times$
and forms $F,H$ of degrees
$q,q-1$ over $\mathcal O$ satisfying $F\bar F-JH\bar H=s^{2q}$ and
\[
 F_0=xAB,\qquad H_0=AC,\qquad
 \bar F_0=yCD,\qquad \bar H_0=BD .
\]
Here $A,B,C,D$ have degree $m$ over $\F_{p^2}$,
$A(1,0)=B(1,0)=C(0,1)=D(0,1)=1$ and
$\gcd(A,D)=\gcd(B,C)=1$. The two pairs share $B,C$.
With primes for the second choice, we have after reduction
\begin{equation}\label{univ:trans}
        A\alpha'D'-A'\alpha D\in\F_{p^2}^\times (xy)^m .
\end{equation}
\end{lemma}
\begin{proof}
Choose $r,w\in\Z_p^\times$ with $b=1+r^2=\Delta w^2$.
Indeed $r^2-\delta w^2=-1$ has $p+1$ solutions modulo $p$
by the field norm, none with $r=0$ and at most two with $w=0$.
Lift $r$ and take a square root for $w$ by Hensel's lemma.
Write $\mu=r^2$. In the notation of Proposition~\ref{allodd:half},
binomial expansion gives $U^q=XP_m+YQ_m$ and
$V^q=XP_m-YQ_m$ with $\deg Q_m\le m$. Hence
\begin{equation}\label{allodd:pell}
 (u-1)^q=(u+\mu)P_m^2-bQ_m^2,\qquad
 P_m(1)=Q_m(1)=(4b)^m ,
\end{equation}
the last values by setting $X=Y$. Fix a pair $f,g$ for $P_m$.

For each choice of sign of $r$ take
\[
 d=\theta w/r,\qquad \lambda=(1+d)^{-1},\qquad
 \alpha=\frac{1-d}{1+d}=\lambda/\bar\lambda .
\]
Then $\lambda\bar\lambda=(1-b/\mu)^{-1}=-\mu$, so $\alpha$ has norm one.
Lemma~\ref{ng:odd} with $R=(w/r)Q_m$ represents $(u-1)^q$,
whose homogenization is $s^{2q}$. Its odd formula reads
\[
 \begin{aligned}
 F&=xf^2+2\lambda Jfg+\alpha Jyg^2,\\
 H&=xf\bar g+\alpha y\bar f g+\lambda(f\bar f+Jg\bar g)+W .
 \end{aligned}
\]
Reduce and set $s=0$, suppressing subscripts on $f,g$. Now
$J=v$ and $W_0=d\lambda(f\bar f-vg\bar g)$ by \eqref{allodd:pell}.
As $2\lambda=1+\alpha$ and $(1\pm d)\lambda$ equals $1$ or
$\alpha$, the asserted factorizations follow with
\begin{equation}\label{allodd:factors}
 A=f+\alpha yg,\qquad B=f+yg,\qquad C=\bar B,\qquad D=\bar A .
\end{equation}
The endpoint values follow from $f\equiv x^m\bmod J$.
A common zero of $A,D$ or $B,C$ away from the endpoints would
give $f\bar f=vg\bar g$, contradicting
$f\bar f-vg\bar g=(4b)^m v^m$. Finally changing the sign of $r$
replaces $\alpha$ by $\alpha'=\alpha^{-1}$, distinct even modulo
$p$ since $2d$ and $2$ are units. As $\alpha D=x\bar g+\alpha\bar f$,
\[
 A\alpha'D'-A'\alpha D
   =(\alpha'-\alpha)(f\bar f-vg\bar g),
\]
which proves \eqref{univ:trans}. For $q=1$ both choices give
$(F,H)=(x,1)$, but the units $\alpha,\alpha'$ are still distinct.
\end{proof}

\subsection{Two columns and their input factors}
Return to $\mathcal R$ with the given $s\in pR_e$, using $\mathsf A,\mathsf B$ for its
letters and $D_0=\mathsf A\mathsf B+\mathsf B\mathsf A$.
Specialize the two pairs of Lemma~\ref{univ:twin} by
\[
 x=c+D_0/(2\theta),\qquad y=c-D_0/(2\theta),\qquad
 J=xy-s^2=-G^2/(4\Delta).
\]
The last equality follows from $UV=\Delta(c^2-s^2)$.
Set $\gamma=\alpha^{-1}$ and $K=\gamma/(2\theta)$, so
$K\bar K=-1/(4\Delta)$. Define an even column $l$ over the
base ring by $l_1+\theta l_2=F+KGH$. Conjugation fixes the
letters, whereas $\#$ fixes $\theta,F,H$ and negates $G$.
Averaging the products of conjugate expressions with $\#$ on
one factor gives
\[
 N(l)=F\bar F-K\bar K G^2H\bar H=F\bar F-JH\bar H=s^{2q}.
\]
Do the same for $l'$ with $\gamma'=(\alpha')^{-1}$.

Use residue variables $u_0,v_0$ and put
\[
 z=u_0+v_0/\theta,\quad w=u_0-v_0/\theta,\quad
 \mathcal U=\{\xi\in\F_{p^2}^\times:\xi^{p+1}=1\}.
\]
Here $w$ is a new coordinate. Thus
$(z,w)\circ\tau=(\theta z,-\theta w)$ and
$x=\theta z^2/2$, $y=-\theta w^2/2$, $G=\delta zw$, writing $\theta$ also for its residue.
On both input and output use coordinates
$(a+\theta b_1,a-\theta b_1)$ in place of $(a,b_1)$.
The residue of $M_l$ from Subsection~\ref{co:all} becomes,
up to a common nonzero factor,
\begin{equation}\label{univ:matrix}
 \begin{pmatrix}F_0&KG H_0\\ \bar K G\bar H_0&\bar F_0\end{pmatrix}
   =\frac{\theta}{2}
       \underbrace{\binom{zA}{-\gamma^{-1}wD}}_{P}
       \begin{pmatrix}zB&\gamma wC\end{pmatrix}.
\end{equation}
Indeed $l_1^\#+\theta l_2^\#=F-KGH$ gives the off-diagonal
signs, and twisting a product of $q$ quadratics contributes
only the common scalar $\delta^{q(q-1)}$. The factorization
uses \eqref{allodd:factors}. For the second matrix replace
$P,\gamma$ by $P',\gamma'$ with the same $B,C$. Both columns
have coprime entries by the endpoint and gcd conditions, which
persist under the substitution of squares. By \eqref{univ:trans},
\begin{equation}\label{univ:det}
 \det(P,P')=-zw(A\alpha'D'-A'\alpha D)
                 \in\bar k^\times(zw)^q .
\end{equation}
\smallskip\noindent\emph{Auxiliary columns.}
Put $a_*=(1+\Delta)/2$. In coordinates $[u_0:v_0]$ use the two
$\tau$-orbits $\Omega_\infty=\{[1:0],[0:1]\}$ and
$\Omega_{a_*}=\{[1:1],[1:\delta]\}$. Since $\delta$ is nonsquare,
these are four distinct $k$-points, all with $zw\ne0$.
For either orbit $\Omega_a$, any $j\ge1$ and any $\eta\in\mathcal U$,
we construct a column $h_j$ of parity $j$ and norm a unit times
$s^j$ whose residue in the new coordinates is proportional to
\begin{equation}\label{univ:aux}
      \binom{z}{\eta w} B_j,\qquad
      \deg B_j=j-1,\qquad \{B_j=0\}\subseteq\Omega_a .
\end{equation}
For $a\in R_e$ put
\begin{equation}\label{eq:aux-matrix}
  N_a=\begin{pmatrix}U-ac&\Delta c-aU\\c-aV/\Delta&V-ac\end{pmatrix},
\end{equation}
and let $N_\infty$ be the coefficient of $a$. Since $U^\#=V$,
each matrix is $M_l$ for its first column $l$. By
$UV=\Delta(c^2-s^2)$ it multiplies norms by $(a^2-\Delta)s^2$
for finite $a$ and by $s^2$ at infinity. The factor $a^2-\Delta$
is a unit since $\delta$ is nonsquare.

The column $h=(\mathsf A,\mathsf B/\Delta)^{\mathsf T}$ has
norm $-2s$ and residue $T=(u_0,v_0/\delta)^{\mathsf T}$.
The two constant columns $d_a$ below have norms $1$ and $1-\Delta$,
both units. For the reduction $N_{a,0}$ of $N_a$, ordinary multiplication
gives $N_{a,0}T=\Phi_a T$ and $N_{a,0}d_a=\psi_a T$ with
\[
 \begin{array}{c|ccc}
 a&d_a^{\mathsf T}&\Phi_a&\psi_a\\\hline
 \infty&(1,0)&-2u_0v_0&-v_0\\
 a_*&(1,1)&(v_0-u_0)(v_0-\delta u_0)&(\delta-1)(v_0-\delta u_0)/2
 \end{array}
\]
Since $\tau^2$ is scalar, left multiplication by $N_{a,0}$
on homogeneous columns introduces only a nonzero scalar twist.
Thus for $i\ge0$ the residues of $N_a^i h$ and $N_a^{i+1}d_a$
are proportional to $T B_{2i+1}$ and $T B_{2i+2}$, respectively,
where $B_{2i+1}=\Phi_a^i$ and $B_{2i+2}=\Phi_a^i\psi_a$.

In the new coordinates $T$ becomes $(z,w)^{\mathsf T}$.
Applying $\left(\begin{smallmatrix}a_0&\Delta b_0\\ b_0&a_0\end{smallmatrix}\right)$
in the original coordinates with $(a_0,b_0)$ nonzero modulo $p$
multiplies norms by a unit and gives \eqref{univ:aux}, since
the residue of $(a_0-\theta b_0)/(a_0+\theta b_0)$ ranges over
$\mathcal U$ by cyclicity of $\F_{p^2}^\times$. For $j=0$ apply
the same transformation to $(1,0)^{\mathsf T}$. The norm is
a unit and the residue in the new coordinates is proportional to
$(1,\eta)^{\mathsf T}$.

\subsection{Attaining the threshold}
We have $M_1=3$ and
\begin{equation}\label{main:M}
 M_e=e^2+e-q_e,\qquad
 q_e=2\left\lfloor\frac{e-2}{4}\right\rfloor+1\qquad(e\ge2),
\end{equation}
since $e^2+e$ is even and $q_e$ is the largest odd integer at most $e/2$.

\begin{lemma}\label{sharp:scalar}
Let $p$ be odd, $t\in\Z_p^\times$ with $-t$ nonsquare modulo $p$,
$b_0\in p\Z_p$ and $e\ge2$. For every positive odd $q\le e/2$
there are matrices of order $e^2+e-q$ satisfying
\[
                     X^2+tY^2=b_0I\pmod{p^e}.
\]
Their reductions are jointly nilpotent, generate a cyclic module
and satisfy \eqref{rank:sharp} with $a=q$. In particular this holds in order $M_e$.
\end{lemma}
\begin{proof}
Take $\Delta=-1/t$ and $s=b_0/2$ in the algebra above.
Set $j=e-2q$. Use the two matrices above to form the column
\begin{equation}\label{univ:sum}
                     M_l h_j+M_{l'}h_{j+1} .
\end{equation}
The two summands have opposite parities. Their norms are unit
multiples of $s^e$ and $s^{e+1}$, respectively, hence zero in
$R_e$. Thus \eqref{univ:sum} is isotropic. By \eqref{univ:matrix} its residue
is $PL+P'L'$ in degrees $e,e+1$, since twists by degree $2q$
only change scalars. In the two auxiliary columns choose
$\nu=\gamma\eta$ and $\nu'=\gamma'\eta'$ independently in $\mathcal U$.
Up to nonzero factors,
\begin{align}
 L\circ\tau&=
 \begin{cases}
     zB-\nu w C,&j=0,\\
     (B_j\circ\tau)(z^2 B+\nu w^2 C),&j>0,
 \end{cases}\label{univ:row1}\\
 L'&=B_{j+1}(z^2 B+\nu'w^2 C).\label{univ:row2}
\end{align}
The forms $B,C$ are evaluated at $(\theta z^2/2,-\theta w^2/2)$.
The sign for $j=0$ comes from $w\circ\tau=-\theta w$. By the endpoint
conditions and \eqref{univ:aux}, both \eqref{univ:row1} and
\eqref{univ:row2} are nonzero at the coordinate points. Thus by \eqref{univ:det} it
remains to exclude common zeros with $zw\ne0$.

For $j=0$ take $\nu'=-\nu$. Since $B_1$ is constant and
$B,C$ are coprime, any common zero satisfies $BC\ne0$ and
$z=w$ by division. Avoiding this one point excludes at most
one $\nu$.

For $j>0$ use $\Omega_\infty$ for $B_j$ and $\Omega_{a_*}$
for $B_{j+1}$. Thus $B_j\circ\tau$ and $B_{j+1}$ have disjoint
zero sets. Write $E_\nu=z^2 B+\nu w^2 C$. On each orbit
at most one $\nu$ gives a zero of $E_\nu$, since $\tau$ negates
$z/w$ and $B,C$ are coprime forms in the squares. As
$|\mathcal U|=p+1\ge4$, choose $\nu$ with $E_\nu$ nonzero on
$\Omega_{a_*}$ and $\nu'\ne\nu$ with $E_{\nu'}$ nonzero on
$\Omega_\infty$. Subtraction rules out common zeros of
$E_\nu,E_{\nu'}$ with $zw\ne0$.
Thus \eqref{univ:gcd} holds in all cases.
Lemma~\ref{lem:free-quotient} now applies with $a=q$.
Left multiplication by the two letters on its free module
gives $X,Y$ with the required properties since
$\mathsf B^2=\Delta(\mathsf A^2-2s)$. Taking $q=q_e$ in \eqref{main:M} gives order $M_e$.
\end{proof}

\Needspace{7\baselineskip}
\section{Divisible targets at nonsplit primes}\label{sec:zeros}

Throughout this section $p$ is odd, $k=\F_p$, $t\in\Z_p^\times$
and $-\bar t$ is nonsquare in $k$. Our first task is to equip
the scalar solutions with frames. If $A,B$ act on $M=k^{2m+1}$,
it suffices to find an $m$-plane $W$ such that
\begin{equation}\label{frame:requirements}
 \rank\bigl(W\xrightarrow{\ xA+yB\ } M/W\bigr)=m
 \quad([x:y]\in\mathbb P^1(\bar k)),\qquad A^2W\not\subseteq W+AW .
\end{equation}
Indeed \cite[Lemma~5.2]{LZEven} gives the frame by choosing bases
of $W$ and $M/W$ and lifting the latter. In that frame,
$W+AW=W\oplus\langle e_1,\ldots,e_m\rangle$, and $\rho(A)$
records the missing coordinate of $Ae_i$ for $1\le i\le m$.
Thus the second requirement makes the row nonzero, as in
\cite[(4.1)]{LZEven}. A simultaneous change of basis of the
sources leaves a scalar target fixed.

\subsection{Frames for large pencils}

\begin{lemma}\label{gf:frame}
Suppose $A,B$ are jointly nilpotent on $M=k^{2m+1}$,
$T=AM+BM$ has dimension $2m$, and
$\rank(xA+yB)\ge m+5$ for all $[x:y]\in\mathbb P^1(\bar k)$.
Then \eqref{frame:requirements} holds for some $W$.
\end{lemma}
\begin{proof}
Put $q=p$, $n=2m+1$. We count matrices $R:k^m\to M$ using
uniform probability.
Let $\mathcal E$ denote invertibility of $[AR,BR]:k^{2m}\to T$.
On $\mathcal E$ take $W=\im R$, of dimension $m\ge5$.

\smallskip\noindent\emph{The last column.}
Write $R_0$ for the first $m-1$ columns. The probability that
$[AR_0,BR_0]$ has a kernel is at most
\[
 \frac{q^{2m-2}}{q-1}q^{-2m}
 +\frac{(q+1)q^{m-1}}{q-1}q^{-m-5}
 \le\frac1{18}+\frac2{729}.
\]
Indeed count nonzero pairs $(u,v)$ up to scaling. For independent
$u,v$, $AR_0u+BR_0v$ is uniform in $T$. For dependent $u,v$
choose a line in $k^{m-1}$ and a rational pencil direction,
then use the rank bound.

Otherwise project $T$ onto $k^2$ along the first $2m-2$ images
by $P$. The last column succeeds when a uniform member of
$\mathcal L=\{[PAv,PBv]:v\in M\}\subseteq M_2(k)$ is invertible.
If evaluation of $\mathcal L$ at every rational direction is onto,
the success probability for $d=\dim\mathcal L$ equals
\[
 1-(q+1)q^{-2}+q^{1-d}.
\]
Indeed each kernel line costs $q^{-2}$, with only the zero matrix
counted $q+1$ times. Since $d\le4$, the success probability is at
least $(1-q^{-1})(1-q^{-2})\ge16/27$.
Failed surjectivity would give a line of $h\in T^*$ killing
$xA+yB$ for some rational direction and killing $AR_0,BR_0$.
There are at most $q^{m-5}/(q-1)$ such candidate lines per
direction by rank, and $hA,hB$ span a line since $T=AM+BM$.
A given line therefore costs $q^{1-m}$, for a total at most
$(q+1)q^{m-5}q^{1-m}/(q-1)\le2/81$.
Hence
\[
 \Pr(\mathcal E)\ge
 \tfrac{16}{27}(1-\tfrac1{18}-\tfrac2{729}-\tfrac2{81})>0.54 .
\]

\smallskip\noindent\emph{Rational directions.}
On $\mathcal E$, a rational failure gives $ZRu=Rv$, $u\ne0$,
for $Z=xA+yB$ in a rational direction. Now $u,v$ are independent
by nilpotence and $\mathcal E$. Each such equation costs $q^{-n}$.
Counting up to scaling gives $(q+1)q^{2m-n}/(q-1)$, at most
$3/10$ for $q\ge5$.

For $q=3$ this gives $2/3$, so condition on each equation.
After a domain basis change, column two is $Z$ times column one
and all others, including column one, are independent and uniform.
Expose $R_0$. If the first images are dependent, $\mathcal E$
fails. Otherwise the conditional success probability is at most
$2/3$ when some evaluation is not onto (its kernel costs at
least $1/3$), or when all are onto and $d\ge3$ by the formula above.

In the remaining case $d=2$ and each evaluation is an isomorphism,
so every nonzero member of $\mathcal L$ is invertible. The determinant of the evaluation map is a binary
quadratic without rational roots. At a root $[1:\lambda]$ over
$K=\F_9$ there is a nonzero $K$-row $h$ on $T$ factoring through
$P$ with $h(A+\lambda B)=0$. For $v\in M$ over $k$, if $hBv=0$ then $hAv=0$,
making $[PAv,PBv]$ singular and hence zero. Thus $hB:M\to K$
has the same kernel as $v\mapsto[PAv,PBv]$, so has $k$-rank two. Count $h$ in the whole
dual of $T$ over $K$, independently of $P$. For each of six
directions there are at most $9^{m-5}/8$ lines killing $A+\lambda B$.
For each candidate with $hB$ of rank two, the probability that
$hB$ kills columns $3,\ldots,m-1$ is $9^{-(m-3)}$. This case
therefore costs at most $1/108$ conditional only on the fixed
equation $ZRu=Rv$. For all odd $q$,
$\mathcal E$ and a rational failure together have probability
at most $\frac23(\frac23+\frac1{108})$.

\smallskip\noindent\emph{Other directions.}
On $\mathcal E$ without rational failure let $U,V$ be the
maps induced by $AR,BR$ into $M/W$. If $(U+\lambda V)u=0$
with $u\ne0$ at a point of degree $d\ge2$, choose
$u\in\F_{q^d}^m$. Its conjugates are independent, being
eigenvectors of $JU$ with distinct eigenvalues for a left
inverse $J$ of $V$ over $k$. Thus its coefficient matrix
$X\in M_{m,d}(k)$ in a field basis has rank $d$, since its
extended column space contains those conjugates. The equation
$(A+\lambda B)Ru=Rv$ reads
\[
                   ARX+BRXC=RY,
\]
where $C$ represents multiplication by $\lambda$ on coefficient
rows and $Y$ represents $v$. By $\mathcal E$ the left side
has rank $d$, so $Y$ has rank $d$. For fixed such $X,Y$ the
equation imposes $nd$ independent linear conditions on $R$.
In a simultaneous strictly upper triangular basis for $A,B$
work from the bottom row up, using surjectivity of right
multiplication by $Y$ on each new row. Such a basis exists
by filtering by the images of words of increasing length.

Count $(u,v)$ up to simultaneous nonzero field scaling and
count conjugate points once. The cost per orbit is at most
$q^{2md-nd}/(q^d-1)$. There are $(q^2-q)/2$ orbits of degree
two and at most $q^d/d$ of degree $d\ge3$. The sum is at most
\[
 \frac1{2q(q+1)}+\sum_{d\ge3}\frac1{d(q^d-1)}
 \le\frac1{24}+\frac1{52},
\]
using $(1-q^{-d})^{-1}\le27/26$ in the sum. Finally, if $W+AW$
is an invariant hyperplane for $A$, its defining row $h$ kills
$A$ by nilpotence and satisfies $hR=0$. This costs at most
$q^{m-4}q^{-m}/(q-1)\le1/162$. Since
$\frac23(\frac23+\frac1{108})+\frac1{24}+\frac1{52}+\frac1{162}
<0.52$, some $W$ works.
\end{proof}

\subsection{Small scalar blocks}

\begin{lemma}\label{frame:small}
For $e=2,3$ and $b\in p\Z_p$ the scalar $bI$ has a
representation by $X^2+tY^2$ modulo $p^e$ in order $M_e$
whose residue pair is jointly nilpotent, cyclic and satisfies
\eqref{frame:requirements}.
\end{lemma}
\begin{proof}
Use Lemma~\ref{lem:free-quotient} with $\Delta=-1/t$, $s=b/2$,
$\delta=\bar\Delta$. Write $A,B$ for the letters and use $N_a$
from \eqref{eq:aux-matrix}. Set $J_-=\diag(1,-1)$,
$l=(1,0)^{\mathsf T}$ and $h=(A,B/\Delta)^{\mathsf T}$.
Use the column $r=F-H$ given by
\[
\begin{array}{c|cc}
 e&F&H\\\hline
 2&N_1l&-J_-N_\infty h/2\\
 3&N_0h&J_-N_\infty^2l/2 .
\end{array}
\]
The norms of $l,h$ are $1,-2s$. Each $N_a$ here multiplies
norms by a unit times $s^2$ and $J_-$ preserves norms.
Hence $F,H$ have zero norm and so does $r$ by opposite parity.
On reduction $N_a h=(D-2aC)h$ and $N_\infty h=-2Ch$.
Consequently $\bar F=(Af,Bf/\delta)^{\mathsf T}$, where
\[
\begin{array}{c|ccc}
 e&f&\bar H^{\mathsf T}& A\bar H_1-B\bar H_2\\\hline
 2&B-A&(CA,-CB/\delta)&2C^2\\
 3&D&(C^2,-CV/\delta)&2C^2 A .
\end{array}
\]
In twisted coordinates $P=(u,v/\delta)^{\mathsf T}$,
$L=f\circ\tau$, so the row in the lemma is $(A,-B)$.
The final column of the table is the negative of $g$ in
Lemma~\ref{lem:free-quotient}, since $\bar r=\bar F-\bar H$. Its only projective zeros
are coordinate points, where $L$ is nonzero.
The resulting free quotients have ranks $5,11$. By $B^2=\Delta(A^2-2s)$ the letters give
a scalar solution with jointly nilpotent residues. The class
of $1$ generates the residue module.

Write each word for its value at this class. The relations give
$2Cf=A\bar H_1+B\bar H_2=0$ by $B^2=\delta C$ and $BV=\delta CA$,
so $Cf=0$. Applying $A$ to
$Af=\bar H_1$ gives $A\bar H_1=0$, i.e.\ $C^2=0$ for $e=2$
and $C^2A=0$ for $e=3$. At $e=2$ the
relations now give $AB=C+CA$, $BA=\delta C+CB$ and
$CA=CB$. The five vectors
$1,A,B,C,CA$ therefore span by stability under $A,B$,
and form a basis. Take $W=\langle1,B-C\rangle$. Modulo $W$
the two ordered image lists are $(A,C)$ and $(C,\delta C-CA)$
in the quotient basis $A,C,CA$. Every nonzero combination has
rank two and $A^2(B-C)=CA\notin W+AW$.

At $e=3$ we have
$C^2A=0$, $AD=C^2$, $BD=-CV$. Applying $A$ to the first two
identities gives $C^3=CD=0$, so $CV=-CU$. Also
$C^2V=B(C^2A)=0$ and $C^2U=C^2D-C^2V=0$. All these equalities
are on the cyclic generator, using centrality of $C,D$.
The action is
\[
\begin{array}{c|ccccccccccc}
 &1&C&C^2&U&CU&A&CA&B&CB&C^2B&D\\\hline
 A&A&CA&0&CB&C^2B&C&C^2&U&CU&0&C^2\\
 B&B&CB&C^2B&CU-\delta CA&0&D-U&-CU&\delta C&\delta C^2&0&CU .
\end{array}
\]
Here $BU=BD-\delta CA$ and $BA=D-U$. The displayed
vectors span by the table, so form a basis. Take
\[
 W=\langle1,C,C^2+B,U+CU,D\rangle .
\]
Modulo $W$ use the basis $A,CA,C^2,CU,CB,C^2B$.
The two images of $\xi\in k^5$ are
\[
 (\xi_1,\xi_2,\xi_5,-\xi_3,\xi_4,\xi_4)^{\mathsf T},
 \qquad
 (0,-\delta\xi_4,-\xi_1,\xi_4+\xi_5,\xi_2,\xi_3)^{\mathsf T}.
\]
Each map is injective. If the first plus $\lambda$ times the
second vanishes over $\bar k$, then $\xi_1=\xi_5=0$,
$\xi_2=\delta\lambda\xi_4$, $\xi_3=\lambda\xi_4$ and
$\xi_4+\lambda\xi_2=\xi_4+\lambda\xi_3=0$.
Since $\delta\ne1$, all entries vanish. The projection of
$A^2(C^2+B)=CB$ is outside the image of the first map,
as required.
\end{proof}

\subsection{Extension and the first nonscalar digit}
The construction in \cite[Proposition~6.3]{LZEven} requires an
extra plane for a nonscalar target. We obtain that plane even
at $n=M_e$ by using only the precision to which the target is scalar.

\begin{proposition}\label{high}
Let $e\ge2$ and let $n\ge M_e$ be odd. Every $A\in pM_n(\Z_p)$
has a controlled representation by $X^2+tY^2$ modulo $p^e$.
\end{proposition}
\begin{proof}
Put $Q(X,Y)=X^2+tY^2$, $\lambda=A_{1,1}$ and let $r\le e$ be
maximal with $A\equiv\lambda I\bmod p^r$. We adapt the proof of
\cite[Proposition~6.3]{LZEven} by choosing the initial dimension
at precision $r$.

\smallskip\noindent\emph{The initial frame.}
For $r=1$ put $d=1$ and use $X=Y=0$ on a line, with empty corners.
For $r\ge2$ put $d=M_r=2m+1$. We need a solution of
$Q(X,Y)=\lambda I$ over $R_r$ with cyclic, jointly nilpotent
residues satisfying \eqref{frame:requirements}.
Lemma~\ref{frame:small} gives this for $r=2,3$.
For $r\ge4$ take $q=q_r$ in Lemma~\ref{sharp:scalar}.
By \eqref{rank:sharp} the sum of the two residue images has
dimension $2m$ and every nonzero pencil member over $\bar k$
has rank at least $d-r-q$. Since
\[
 d-r-q-m=(r^2-r+1-3q)/2\ge5
\]
with equality at $r=4$ and the bound following from $q\le r/2$
for $r\ge5$, Lemma~\ref{gf:frame} applies.

For $d>1$ lift the resulting residue frame, in which
$\rho(\bar X)\ne0$. By \cite[(5.2)]{LZEven}, for block diagonal
$T$ over $k$ the corners of $([\bar X,T],[\bar Y,T])$ can be
prescribed independently. Thus once the corners are correct
modulo $p^j$, conjugation by $I+p^jT$ for a suitable lifted $T$
corrects them modulo $p^{j+1}$ without changing the scalar norm.
This gives exact corners over $R_r$.

\smallskip\noindent\emph{Adjoining planes.}
Starting in order $d$, adjoin planes over
$R_r$ until the order is $n$. In each step let $a$ be the first
upper basis vector and $L=Y+I$, initially invertible by nilpotence
modulo $p$. The specialization of \cite[Lemma~5.12]{LZEven} to
a scalar plane with basis $f,g$ is
\[
 \widehat X=\begin{pmatrix}X&-tLa&0\\0&0&1\\0&\lambda-t&0\end{pmatrix},
 \qquad
 \widehat Y=\begin{pmatrix}Y&L^{-1}XLa&a\\0&1&0\\0&0&1\end{pmatrix}.
\]
The mixed columns of $\widehat X^2$ are $-tXLa,-tLa$ and those
of $\widehat Y^2$ are $XLa,La$. Thus the norm is again scalar
with value $\lambda$, and $\widehat Y+I$ has invertible
diagonal blocks $L,2I_2$. Prepend $f$ to the upper list and $g$
to the lower list. Since $\widehat Xg=f$ and $\widehat Yg=a+g$,
the corners are again the prescribed ones. The old row entries
persist, and the first extension of a line gives the entry $-t$.
If $r=e$, the resulting pair works with target basis $I_n$.

\smallskip\noindent\emph{Correcting the remaining digits.}
Suppose $r<e$. Then $d<n$ by \eqref{main:M} for $r\ge2$ and
trivially for $r=1$. Lift the pair to $\Z_p$ with exact corners.
On the initial space $C\subset k^n$ the operator $\bar Y$ is
nilpotent and on the quotient it is unipotent. Hence $k^n=C\oplus U$
where $U\ne0$ is the generalized $1$-eigenspace.
Let $\mathcal C$ consist of the matrices $Z$ anticommuting with
both residues. Each $Z$ takes the generalized $\alpha$-eigenspace
of $\bar Y$ into that for $-\alpha$, so it preserves $C$ and
kills $U$ since $p$ is odd. Choose a cyclic vector
$w$ for $(\bar X,\bar Y)$ on $C$. Evaluation $Z\mapsto Zw\in C$
is injective on $\mathcal C$, as $Z$ passes through each word up to sign.

Write $A=\lambda I+p^rD$. By maximality $\bar D\ne0$, so
$\bar D_{1,1}=0$ makes $\bar D$ nonscalar. Choose $v$ with
$v,\bar Dv$ independent, since an operator preserving every line
is scalar. Fix a lift $z$ of a nonzero
vector in $U$. Choose $S\in\SL_n(\Z_p)$ sending $(\bar z,w)$
to $(v,\bar Dv)$ modulo $p$ by lifting two completed bases and
scaling a third vector to adjust the determinant. Thus
$D_0=S^{-1}DS$ satisfies $\bar D_0\bar z=w$.
For a row $h$ over $\Z_p$ with $hz=0$ set
\[
 P_h=I+zh,\qquad B(h)=(SP_h)^{-1}A(SP_h)=\lambda I+p^rP_h^{-1}D_0P_h.
\]
We have $\det P_h=1$ and $P_h^{-1}=I-zh$.

Start with $h=0$ and $i=r$. Given $Q(X,Y)\equiv B(h)\bmod p^i$
with $i<e$, write $E_i=p^{-i}(B(h)-Q(X,Y))\bmod p$.
By injectivity we may prescribe a row on $\mathcal Cw$ by
$\bar\ell Zw=-\tr(ZE_i)$ for all $Z\in\mathcal C$.
Extend it to vanish on $U$ and lift with $\ell z=0$ using a basis
beginning with $z$. For $h'=h+p^{i-r}\ell$ we have $h'z=0$ and
the exact identity
\[
 p^{-i}\bigl(B(h')-B(h)\bigr)
 =D_0z\ell-z\bigl(\ell D_0P_h+h'D_0z\ell\bigr).
\]
Modulo $p$ the second term pairs trivially with $\mathcal C$
since $Z\bar z=0$, even at $i=r$. The first pairs with $Z$ to
give $\bar\ell Zw$. Hence the new error digit lies in
$\mathcal C^\perp=\im dQ_{\bar X,\bar Y}$ by trace duality
\cite[(5.1)]{LZEven}.

In a preimage of this digit we can cancel both corners by the
commutator variations above, since their differential is
$[Q(\bar X,\bar Y),T]=0$ and the corner map is onto
in the enlarged frame as well. Add $p^i$ times a lift of the resulting
pair with zero corners to $(X,Y)$. This solves the equation for
$B(h')$ modulo $p^{i+1}$ since $2i\ge i+1$, without changing
the corners or residues. Replace $h$ by $h'$ and increment $i$.
At $i=e$ we obtain \eqref{eq:controlled} with basis $SP_h$ reduced
modulo $p^e$.
\end{proof}

\Needspace{7\baselineskip}
\section{Boundary maps for the scalar obstruction}\label{ob:sec}
We turn to necessity. The obstruction comes from a scalar of
valuation one. We associate two maps to a putative solution and
compare their Smith orders before and after reduction. Section~\ref{sharp:sec}
uses both lists to prove the lower bound on $n$.

Let $\cO$ be a discrete valuation ring with uniformizer $\pi$ and
residue field $k$ of odd characteristic. Until we return to the
classification in Subsection~\ref{sec:end}, assume that $n$ is odd, $e\ge2$,
and that $X,Y,E\in M_n(\cO)$ satisfy
\begin{equation}\label{pr:source}
 X^2+tY^2=\pi\rho I+\pi^e E,\quad t,\rho\in\cO^\times,\quad
 \Delta=-1/t,\quad\delta=\bar\Delta\text{ nonsquare}.
\end{equation}
We may replace $k$ by a purely transcendental extension, adjoining
indeterminates to $\cO$ and localizing at $(\pi)$. This preserves
nonsquareness and lets us work over an infinite field.

\begin{lemma}\label{pr:joint}
In odd dimension, if \eqref{pr:source} is soluble it has a
solution with jointly nilpotent residues for the same $t,\rho,e$.
\end{lemma}
\begin{proof}
Over $\cO/(\pi^e)$, $C=X^2=\pi\rho I-tY^2$ and $D=XY+YX$
commute with both sources by $[X,D]=[X^2,Y]$ and $[Y,D]=[Y^2,X]$.
Split by $C$, then by $D$ on the nilpotent part of $C$.
This is the Fitting decomposition into kernel and image of a high
power. Both are invariant under $X,Y$ and free, since they are
direct summands over a local ring.

On a summand of rank $m$ where $C$ is invertible,
$\bar Y^2=\delta\bar X^2$ gives
$\delta^m=(\det\bar Y/\det\bar X)^2$, so $m$ is even.
Where $C$ is nilpotent and $D$ invertible, use instead
$X+Y,\Delta X+Y$ modulo $\pi$. The second square is $\delta$
times the first, and the first is $(1+\delta)\bar C+\bar D$,
invertible since the summands commute. Again the rank is even.
On the remaining summand $\bar C,\bar D$ are commuting nilpotents.
Using $\bar Y\bar X=\bar D-\bar X\bar Y$,
$\bar X^2=\bar C$ and $\bar Y^2=\delta\bar C$ rewrites each word
as a linear combination of monomials $\bar C^a\bar D^b\bar X^i\bar Y^j$ of the
same degree $2a+2b+i+j$, with $i,j\le1$. Long words therefore
vanish. Restore the discarded even rank with copies of
$(\left(\begin{smallmatrix}0&\pi\rho\\1&0\end{smallmatrix}\right),0)$,
each of norm $\pi\rho I_2$ with jointly nilpotent residues.
Lift the entries, allowing $E$ to change.
\end{proof}

\subsection{Paired blocks and their orders}\label{sec:pairedsymbols}

Use the ring
\[
 \mathcal D=\cO[\xi_0,\xi_1,\upsilon_0,\upsilon_1]/
 (\xi_0\upsilon_0-\Delta^{-1}\xi_1\upsilon_1-\rho\pi).
\]
It is a domain by primitivity and irreducibility, and $(\pi)$ is
prime by the same argument over $k$. The order at the origin
$\mathfrak m=(\xi,\upsilon)$ has graded ring
$R=k[x_0,x_1,y_0,y_1]$, where $x_i,y_i$ are the symbols of
$\xi_i,\upsilon_i$. Indeed the defining relation in the ambient
local ring has linear initial form $-\bar\rho\operatorname{in}(\pi)$,
so quotienting eliminates that variable. In $\mathcal D$ the weight
of $\pi$ is two and its symbol is
\[
 P=(x_0y_0-\delta^{-1}x_1y_1)/\bar\rho .
\]
Let $*$ exchange the two variable pairs. Give $\xi,\upsilon$ degrees
$1,-1$ respectively, and constants degree zero. Work with the ring
$\mathcal H$ of blocks
\[
 \begin{pmatrix}f&g\\g^*&f^*\end{pmatrix},
 \qquad \deg f=0,\quad\deg g=1,
 \qquad a=\begin{pmatrix}0&\xi_0\\\upsilon_0&0\end{pmatrix},
 \quad b=\begin{pmatrix}0&\xi_1\\\upsilon_1&0\end{pmatrix},
\]
where $f,g$ are homogeneous for this signed grading and denominators
of degree zero nonvanishing at the origin are allowed. In particular
$a^2-\Delta^{-1}b^2=\pi\rho I_2$. We write a block matrix also for
its ordinary expansion, in which the two positions of each block
are called plus and minus. Determinants always refer to that expansion.

\begin{lemma}\label{lb:blocks}
Allowing all nonzero denominators of degree zero gives a division
ring. The minimum entry order $\omega$ is additive on products of
blocks. For a nonsingular square block matrix $G$ the order of
$\det G$ is $2d$, where $d$ is the sum of the pivot orders.
Its initial form is $(-1)^d FF^*$ for a rational bihomogeneous $F$.
Two such initial forms of equal weight cannot differ by a
nonsquare constant factor.
\end{lemma}
\begin{proof}
A nonzero block of weight $j$ has leading entries $h,h^*$ in the
diagonal positions for $j$ even and in the opposite positions for
$j$ odd. Indeed $h$ has bidegree
$(\lceil j/2\rceil,\lfloor j/2\rfloor)$ by the signed grading,
also for fractions. Thus leading blocks multiply without cancellation
and the ordinary inverse is again of the prescribed form by the
adjugate formula. In $\mathcal H$ precisely the blocks of weight
zero are units. Elimination gives the determinant formula, since
interchanging two block rows has sign $+1$. For equal weights a
constant ratio is $hh^*$ with $h$ rational and bihomogeneous.
Set $x_0=y_0=1$. Then $h$ stays nonzero and $*$ exchanges $x_1,y_1$.
The valuation of $hh^*$ at $x_1-y_1$ is twice that of $h$, so $h$
is a unit there. Reduction gives a square in $k(x_1)$, hence in $k$.
\end{proof}

Reduction modulo $\pi$ gives the second order. Put
$K=k(u)$ and let $\iota$ be the $k$-involution $u\mapsto\delta/u$.
In $L=K[[\mathsf y;\iota]]$ we have $\mathsf y f=\iota(f)\mathsf y$.
Represent $f\in K$ by $\diag(f,\iota(f))$ and
$\mathsf y$ by $\left(\begin{smallmatrix}0&w\\w&0\end{smallmatrix}\right)$.
Substituting $\xi=w(1,u)$ and $\upsilon=w(1,\delta/u)$ sends
$a,b$ to $A=\mathsf y,B=u\mathsf y$. The images of $\mathcal H$
lie in the degree completion
\[
 T=\widehat{k\langle A,B\rangle/(B^2-\delta A^2)}
 \ \subset L,\qquad J=(A,B).
\]
Indeed a word of length $j$ gives $u^i\mathsf y^j$ up to a scalar,
with every $-\lfloor j/2\rfloor\le i\le\lceil j/2\rceil$ attained
by choosing the positions of $B$. These $j+1$ terms have the full
dimension by Subsection~\ref{co:all}. The same range follows for
any block from its signed degrees, expanding unit denominators.
Thus $T\cap\mathsf y^jL=J^j$. Geometrically this substitution
restricts symbols to the curve $\Gamma=(P)$ on
$\PP^1\times\PP^1$, parametrized by $y=(x_1,\delta x_0)$.

Both the valuation ring of $\omega$ and $L$ admit Smith reduction.
Move an entry of least order to the first position, clear its row and
column by division on the appropriate sides, and repeat. Units of $L$
are the series with nonzero constant term, by recursive inversion.
The pivot orders are intrinsic since cokernel lengths modulo the
$j$th power of the maximal ideal give their sums truncated at $j$.
We call the lists weighted and residual. In either case the residue
division ring is commutative, by the diagonal leading blocks.
For a square matrix over $\mathcal H$ the residual sum is at least
the weighted sum, counting singularity as infinite order. Indeed the specialized determinant has $w$-order twice
the residual sum, by Smith reduction. Equality for a nonsingular
matrix holds precisely when the leading determinant survives on
$\Gamma$.

\subsection{A length comparison}
Write free left modules as rows and free right modules as columns.
\begin{lemma}\label{ob:length}
Let
\[
              T^s\xrightarrow{D}T^{s+t}\xrightarrow{S}T^t,
                 \qquad DS=0,
\]
where the maps are right multiplication. Suppose
$\operatorname{coker}S$ and the cokernel of the column map
given by left multiplication by $D$ both have finite $k$-dimension
$n$. Let $a_1,\ldots,a_t$ and $b_1,\ldots,b_s$ be the orders
of the Smith entries over $L$ of $S$ and $D$ respectively.
Then
\[
        \sum_i a_i=\sum_j b_j,\qquad
        n\ge \tfrac12\left(\sum_i a_i^2+\sum_j b_j^2\right).
\]
\end{lemma}
\begin{proof}
Both matrices have the indicated full ranks, since the two images
contain all vectors of sufficiently high order. Indeed each simple
factor of either finite-dimensional cokernel is killed by $J$,
as $T$ is local by the geometric series.

For an $L$-submodule $N\subset L^r$ with finite colength and
Smith orders $c_i$, put $F(d)=d(d+1)/2$ for $d\ge0$. We claim
\[
       \dim_k T^r/(N\cap T^r)\ \ge\ \sum_{i=1}^r F(c_i).
\]
In degree $d$ the initial coefficients of elements of $N$ of
order at least $d$ form a $K$-space of dimension
$h_d=\#\{i:c_i\le d\}$, by Smith reduction since invertible
changes preserve every order filtration. Project onto $h_d$
coordinates injectively on this space. For $N\cap T^r$ each
such coordinate has only $d+1$ dimensions over $k$, giving
at most $h_d(d+1)$ dimensions in this degree. Summing
$(r-h_d)(d+1)$ proves the claim. It holds for right modules
as well, using right coefficients.

Fix $q\ge\max_j b_j$. Let
\[
 I=T^t\cap (\mathsf y^q L^{s+t})S,\qquad
 H=T^s\cap\{x\in L^s:xD\in \mathsf y^qL^{s+t}\}.
\]
Before intersection the two lattices have Smith orders
$q+a_i$ and $q-b_j$, respectively, by diagonalizing each map
separately. We have $J^qT^{s+t} S\subset I$. The map
$T^{s+t}/J^qT^{s+t}\to T^t/I$ induced by $S$ has cokernel of
dimension at most $n$ and kernel containing the image of $D$
modulo $J^q$, of dimension $\dim_k T^s/H$. Thus
\[
\begin{aligned}
 n&\ge \sum_i F(q+a_i)-(s+t)F(q)+\sum_j F(q-b_j)\\
  &=(q+\tfrac12)\Bigl(\sum_i a_i-\sum_j b_j\Bigr)
        +\tfrac12\Bigl(\sum_i a_i^2+\sum_j b_j^2\Bigr).
\end{aligned}
\]
Letting $q$ grow shows $\sum_i a_i\le\sum_j b_j$.
For the column complex the same argument exchanges the two lists,
giving equality and the stated estimate.
\end{proof}

\subsection{The boundary maps and complementary blocks}

Hereafter $s,t$ are matrix sizes. The scalar weight in
\eqref{pr:source} is encoded by $\Delta$.
\begin{lemma}\label{ob:reduce}
There are matrices $D,S$ over $\mathcal H$ of sizes $s\times(s+t)$
and $(s+t)\times t$, with $s,t>0$, all entries of positive weight,
and $DS=\pi^e Z$ over $\mathcal H$. Their reductions $D_0,S_0$ in $T$
satisfy Lemma~\ref{ob:length}'s hypotheses. For all $t$ rows of $S$
forming $C$ and the complementary $s$ columns of $D$ forming $E$,
\begin{equation}\label{ob:complement}
                     \det C\equiv\eta\det E\pmod{\pi^e}
\end{equation}
in $\mathcal D_{\mathfrak m}$, with a common unit $\eta$ whose
constant residue is in the square class of $\delta$. This persists
under arbitrary basis changes over $\mathcal H$, with a corresponding
change of unit.
\end{lemma}
\begin{proof}
Use Lemma~\ref{pr:joint} and start with
\[
 D=(X-aI,\ Y-bI),\qquad S=\binom{X+aI}{-\Delta^{-1}(Y+bI)}.
\]
Then $DS\equiv0\bmod\pi^e$ by \eqref{pr:source}.
For the row cokernel of $S$ modulo $\pi$, let $e_i$ denote the
standard generators. The relations are
$A e_i=-\sum_j\bar X_{ij} e_j$ and
$B e_i=-\sum_j\bar Y_{ij} e_j$.
These present the $n$-dimensional left module with matrices
$-\bar X^{\mathsf T},-\bar Y^{\mathsf T}$ on coordinate columns.
Indeed the relation of $T$ holds, and joint nilpotence gives
an action of the completion. Conversely all words of a fixed
sufficiently large length kill every generator by substitution.
Grouping words by their final letters of that length reduces
every series on the generators to a constant linear combination.
The same argument on the right gives the column cokernel of $D$,
with $e_i A=\sum_j\bar X_{ji}e_j$ and $e_i B=\sum_j\bar Y_{ji}e_j$.
Both have dimension $n$.

Let $D_1,S_2$ be the first and last square blocks, respectively.
Putting $c=\xi_0\upsilon_0$ gives
\[
 \det D_1=\det(X^2-cI),\qquad
 \det S_2=\Delta^{-2n}\det(Y^2-\Delta(c-\pi\rho)I).
\]
These follow by grouping the two positions separately, or by
diagonalizing $a,b$ individually. Both are units at $(\pi)$ since
$c$ is transcendental modulo $\pi$, and their ratio is $\Delta^n$
modulo $\pi^e$. Work at $(\pi)$ modulo $\pi^e$. For
$W=\binom{D_1^{-1}}0$ the matrix $[S,W]$ is invertible with bottom
inverse rows $D$, and determinant $\Delta^{-n}$. Complementary minors
give \eqref{ob:complement} with this determinant as $\eta$, since
permutations of pairs have positive sign. Under
$D\mapsto L_1DL_2$, $S\mapsto L_2^{-1}SL_3$ use
$L_2^{-1}WL_1^{-1}$. This multiplies $\eta$ by
$\det L_3/(\det L_1\det L_2)$, a unit with square residue as constant
blocks are scalar. The congruence descends by primality of $\pi$.

Now isolate all unit pivots of $D$ by invertible operations.
The corresponding rows of $S$ are zero modulo $\pi^e$.
Isolate the unit pivots of the remaining part of $S$, preserving
the first summand. The corresponding columns of the remaining
part of $D$ vanish modulo $\pi^e$. Thus modulo $\pi^e$ the
matrices have the forms
\[
 \begin{pmatrix}I&0&0\\0&D&0\end{pmatrix},\qquad
 \begin{pmatrix}0&0\\S&0\\0&I\end{pmatrix}
\]
where the surviving blocks now bear the names $D,S$.
Deleting the identity pairs preserves both endpoint cokernels
over $T$. Each deletion removes one middle coordinate
and one endpoint coordinate, giving the asserted sizes with
$s,t>0$ since both cokernels are nonzero. The congruence for the
surviving blocks follows by including the two identity blocks
in the respective complementary selections. Any further changes
on the surviving coordinates extend by the identity on the
deleted coordinates.
\end{proof}

\begin{lemma}\label{ob:generic}
After a generic constant change of the middle basis write
\[
 S=\binom C U,\qquad D=(V,E),\qquad VC+EU=\pi^e Z.
\]
The square blocks $C,E$ attain the full Smith lists of $S,D$,
respectively, for both orders. Thus $UC^{-1},E^{-1}V$ have
nonnegative weight, and the analogous products of the residual
blocks are integral over $L$. The weighted sums $d_C,d_E$ are both
at least $e$.
\end{lemma}
\begin{proof}
Use a matrix of independent indeterminates, extending $\cO$ as
above. Both residual cokernels are killed by a power of $J$, so
extension of constants preserves their dimensions. In a full column rank Smith factorization, the rectangular
left factor has independent columns modulo the valuation ideal.
A suitable selection of rows is invertible there, so the same is
true of a generic constant projection. The argument for columns
uses the inverse change. First apply this over $L$, where full rank
follows from Lemma~\ref{ob:length}. The selected determinants
remain nonzero before specialization, giving full weighted ranks.
Apply the argument to the weighted factorizations of the original
matrices. All four nonvanishing conditions hold simultaneously
by independence of the parameters. Cancelling the common Smith
factors gives the claims about the products. Finally the order
of $\det C-\eta\det E$ is $2\min(d_C,d_E)$ by
Lemma~\ref{lb:blocks}. Use \eqref{ob:complement}.
\end{proof}

\subsection{A bound for polynomial rows}
The following estimate over a field $\kappa$ will be used twice.
\begin{lemma}\label{lem:binarycost}
Let $M$ have $t$ columns and rank $t$ over $\kappa(u)$.
Represent its maximal minors up to a common rational factor by
binary forms of the same degree $g$ with gcd one. For $l\ge0$
the image of polynomial rows of degree at most $l$ under $M$
has dimension at most $t(l+1)+g$ over $\kappa$.
\end{lemma}
\begin{proof}
Choose a minor whose binary form $F$ does not vanish at infinity
and multiply $M$ on the right by the inverse of its square block.
The new maximal minors are ratios with denominator $F$. This
includes all entries up to sign, since the rows include $I_t$.
All are bounded at infinity. Over $\kappa[u]$ the row module
contains $\kappa[u]^t$ with quotient of dimension $g$. Indeed
at each irreducible polynomial the local length is the largest
pole order of a maximal minor by Smith reduction, hence the
multiplicity in $F$ by coprimality. Sum with residue degrees.
The image meets $\kappa[u]^t$ in polynomials of degree at most
$l$ by the bound at infinity, so its dimension is at most
$t(l+1)+g$.
\end{proof}

\Needspace{7\baselineskip}
\section{The sharp lower bound and the classification}\label{sharp:sec}

\begin{theorem}\label{sharp:main}
If \eqref{pr:source} has a solution of odd order $n$ with $e\ge2$, then
$2n\ge 2e^2+e$.
\end{theorem}

We first prove the lower bound. Apply Lemmas~\ref{ob:reduce}
and~\ref{ob:generic}, and put $N=s+t$, $S=\binom C U$, $D=(V,E)$,
so that $DS=\pi^e Z$. Write $(a_i)_{i=1}^t,(b_j)_{j=1}^s$ for
the decreasing weighted Smith lists of $S,D$, with maxima
$\alpha,\beta$ and sums $d_C,d_E$. Denote the residual lists of
$S_0,D_0$ in Lemma~\ref{ob:length} by $(a_i^{\rm res}),(b_j^{\rm res})$.
Let $\kappa$ be the residue field after adjoining the parameters
of the generic middle basis, and extend $R,T,L$ accordingly.
For a bihomogeneous form $f$, $\deg f$ denotes its total degree,
also its degree on $\Gamma$ when the restriction is nonzero.
Write $H_1,H_2$ for the initial forms of
$\det C,\det E$, of bidegrees $(d_C,d_C),(d_E,d_E)$. Each has
even order along $\Gamma$ by Lemma~\ref{lb:blocks}, since
$P^*=P$. If $d_C=d_E=d$, that lemma and \eqref{ob:complement} give
\begin{equation}\label{sharp:H}
 H_1-\bar\eta H_2=P^e H,\qquad H\ne0,\qquad
 \operatorname{bideg} H=(d-e,d-e).
\end{equation}
Here $\bar\eta$ denotes the constant residue of the multiplier.

We count the middle rows twice. Truncation just before weight $2e$
will force the two lists to have equal sums if the asserted bound
fails. Including weight $2e$ then gives the extra constraint needed
for a contradiction.

\subsection{Diagonal dimensions and truncated rows}

For a finitely generated bigraded module $M$ over
$R=\kappa[x_0,x_1,y_0,y_1]$ with the usual two degrees, put
$\partial_b M=\dim M_{b,b}-\dim M_{b-1,b-1}$ for $b$ large.
Write $R(c,d)_{i,j}=R_{i+c,j+d}$. Then
\begin{equation}\label{eq:diag-difference}
 \partial_b R(c,d)=2b+c+d+1,\qquad
 \partial_b M=\sum_f(\deg f)\operatorname{length}_{R_{(f)}}M_{(f)}
 \quad\text{if $M$ is torsion},
\end{equation}
where $f$ runs over irreducible forms up to scalars. Indeed diagonal
dimensions are eventually polynomial. For a shifted cyclic module
this follows by counting monomials outside a finitely generated
initial ideal by inclusion-exclusion, and a filtration by homogeneous
generators suffices in general. For a nonzero bihomogeneous ideal
$I$ with gcd $F$, the quotient $R/I$ maps onto $R/(F)$ with bounded
diagonal kernel. In fact the kernel is a shift of $R/(I:F)$,
and an ideal of gcd one contains two coprime forms unless it is
the unit ideal. Fix a nonzero form in the ideal. For each of its
irreducible factors choose an element avoiding that factor, then
multiply by a monomial still avoiding it to reach a common large
bidegree. Since $\kappa$ is infinite, a linear combination avoids
all the factors at once. The quotient by this regular pair has bounded
diagonal dimensions by subtracting the two shifts and adding back
their sum. Thus the kernel has eventually constant diagonal dimensions,
and $\partial_b(R/I)=\deg F$. Localization at each $(f)$ and
additivity give \eqref{eq:diag-difference}.

Put $\widehat P=(x_0y_0-\Delta^{-1}x_1y_1)/\rho$ over $\cO$ and use
\[
 \mathcal B=\cO[x_0,x_1,y_0,y_1,W]/(\pi-W\widehat P),\qquad
 W=w^2,\quad \xi_i=wx_i,\quad\upsilon_i=wy_i .
\]
Give $W$ bidegree $(-1,-1)$. The relation is primitive and linear in $W$, so this is a
domain with $\mathcal B/(W)=R$.
In $\mathcal B[w]/(w^2-W)$ let $*$ exchange $x,y$ and fix $w$.
Modulo $w^r$ all scaled denominators from $\mathcal H$ are units. A row in one block is
$(v_+,wv_-)$, with $v_\pm$ in $\mathcal B$ modulo
$W^{\lceil r/2\rceil},W^{\lfloor r/2\rfloor}$ respectively.
For bidegree $(i,j)$ use $v_+$ of degree $(i,j)$ and $v_-$ of
degree $(i+1,j)$. Right multiplication by the blocks of $\mathcal H$
preserves these degrees. Denote this row module by $B_r$.
Filtering by powers of $w$, its weight-$j$ piece is
\[
                 L_j=R(\lceil j/2\rceil,\lfloor j/2\rfloor)
                 \qquad(0\le j<r).
\]
The ring $\mathcal B_{(W)}$ is a Noetherian local domain with
nonzero principal maximal ideal, hence a DVR with residue field
$\operatorname{Frac}R$. Adjoining $w$ with $w^2=W$ gives a DVR
with uniformizer $w$ and the same residue field, since $w^2-W$
is Eisenstein. Here the $w$-order detects $\omega$ since a nonzero
initial form remains nonzero after scaling. Smith operations over the weighted valuation ring act
invertibly on generic rows with these filtrations. Indeed their
entries have no negative powers of $w$ and the required parities,
by cancelling the leading powers in numerator and denominator.
A pivot of weight $a$ shifts each graded position by $a$.

Take $\lambda\in\{0,1\}$, $r=2e+\lambda$ and an integer
$\lambda\le\tau\le r$.
Subscripts $\ge i$ impose weight at least $i$. Call a row
$z\in B_r^N$ admissible if generically
\begin{equation}\label{sharp:admissible}
 z=\ell D+z',\qquad \omega(\ell)\ge\lambda,\qquad \omega(z')\ge\tau .
\end{equation}
Here $\omega$ on scaled rows means $w$-order. Write $\mathcal U$
for the admissible rows and $K_Q=\{z\in\mathcal U:zS=0\}$. Put
\[
 Q^-=B_r^N/\mathcal U,\qquad Q^+=\mathcal U S,\qquad Q=B_r^N/K_Q .
\]
Since $\mathcal U/K_Q\simeq Q^+$, we have an exact sequence
$0\to Q^+\to Q\to Q^-\to0$. These are bigraded
modules. Indeed the generic condition is stable under independent
unit scalings $x\mapsto A x$, $y\mapsto B y$, $W\mapsto W/(AB)$,
with $v_-$ additionally multiplied by $A^{-1}$. These act by
$A^iB^j$ on degree $(i,j)$. Vandermonde
inversion separates the finitely many homogeneous parts, choosing
units whose relevant powers give independent evaluations over the
infinite residue field. Multiplication by $\widehat P$ is injective
on all three modules. For $Q^-$ this follows from the generic
definition, and for $Q^+$ from the free graded pieces of $B_r^t$.

Filter $Q^+$ by output weight and denote its weight-$j$ piece by
$\mathcal J_j\subset L_j^t$. Its rank is $\nu_j=\#\{i:\tau+a_i\le j\}$, since
generically $\ell DS=0\bmod w^r$ and every $z'$ of weight at least
$\tau$ is available. For $\nu_j=t$ let $Z_j$ be the gcd of the
determinants of $t$ homogeneous rows of $\mathcal J_j$. If $j=2e$ occurs
in full rank, put $m=\ord_P Z_{2e}$. For its determinants $f$ let
$b_0$ be the degree of the binary gcd of $(f/P^m)|_\Gamma$.
Set
\begin{equation}\label{sharp:defA}
 \begin{gathered}
 \mathcal A=\sum_{\tau+\alpha\le j<2e}\deg Z_j
       +\begin{cases}2m+b_0&\lambda=1,\ \tau+\alpha\le2e,\\
                        0&\text{otherwise},\end{cases}\\
 a_i'=\min(a_i,r-\tau),\qquad b_j'=\min(b_j,\tau-\lambda),\qquad
 \epsilon=\sum_i a_i'-\sum_j b_j'.
 \end{gathered}
\end{equation}

\begin{lemma}\label{sharp:lower}
With these cutoffs,
\[
 n\ \ge\ \tfrac12\left(\sum_i(a_i')^2+\sum_j(b_j')^2\right)
             +(\tau+\tfrac12-\lambda)\epsilon+\mathcal A .
\]
\end{lemma}
\begin{proof}
We bound the size of a middle quotient by counting diagonal
pieces, then compare it with the two endpoints to obtain the
inequality for $n$.

\smallskip\noindent\emph{The two filtrations.}
Take $b$ sufficiently large, set $l=2b$ and write $F(i)=i(i+1)/2$.
For truncated modules define $\partial_b$ using $\cO$-lengths
in place of dimensions. Each bidegree has finite length by the
finite $W$-filtration, whose factors are finitely generated over $R$.
The difference is additive. If a module vanishes at $(W)$, its
$W$-graded pieces are torsion over $R$, so its difference is
eventually constant and nonnegative by \eqref{eq:diag-difference}.

Let $\overline Q$ be $Q/\widehat P Q$ modulo its torsion over $R/(P)$.
This quotient is bigraded by the scaling argument above. Since
$\widehat P$ has bidegree $(1,1)$ and acts injectively on $Q$,
$\dim_\kappa(Q/\widehat P Q)_{b,b}=\partial_b Q$. We claim that
\begin{align}
 NF(l)+\dim_\kappa\overline Q_{b,b}
 &\le NF(l+\tau)-\sum_j\big(F(l+\tau-b'_j)-F(l+\lambda)\big)
 \notag\\
 &\quad +tF(l+r)-\sum_i F(l+\tau+a'_i)-\mathcal A .
 \label{sharp:mid}
\end{align}

For $Q^-$ discard the weights $\ge\tau$, all of which are
admissible. The ambient module $B_\tau^N$ contributes
$N\sum_{0\le i<\tau}(l+i+1)=N(F(l+\tau)-F(l))$, with $B_0=0$.
Filter the image of $D$ by \emph{input} weight, putting
$\mathcal F_i=(B_{\tau,\ge i}^s)D\subset B_\tau^N$ for $\lambda\le i\le\tau$.
After localization at $(W)$ each pivot of weight $b_j$ carries
position $i$ to $i+b_j$. Thus
\[
 \rank_R(\mathcal F_i/\mathcal F_{i+1})=\#\{j:i+b_j<\tau\}
 \qquad(\lambda\le i<\tau).
\]
A layer of rank $h$ is a quotient of $L_i^s$ and contains $h$
independent copies of $L_i$, obtained by selecting generically
independent generators. The cokernel is torsion, so the layer
contributes at least $h(l+i+1)$.
The image of $\mathcal U$ in $B_\tau^N$ contains $\mathcal F_\lambda$
with quotient zero at $(W)$ by \eqref{sharp:admissible}. Thus we
subtract at least
$\sum_j\sum_{\lambda\le i<\tau-b'_j}(l+i+1)$, giving the first
line of \eqref{sharp:mid} after adding $NF(l)$.

For $Q^+$ use \emph{output} weight. Projection onto $\nu_j$
generically independent coordinates embeds $\mathcal J_j$ in
$L_j^{\nu_j}$, since $\mathcal J_j$ is torsion-free. The contribution
is at most $\nu_j(l+j+1)$. In full rank the cokernel has length
$\ord_f Z_j$ at each $(f)$ by Smith reduction, so we can subtract
$\deg Z_j$ by \eqref{eq:diag-difference}. Before these deductions the
sum is $\sum_i\sum_{\tau+a'_i\le j<r}(l+j+1)
=tF(l+r)-\sum_i F(l+\tau+a'_i)$.

\smallskip\noindent\emph{The last layer.}
If weight $2e$ occurs in full rank, we replace its deduction by
$2m+b_0$. Indeed $\mathcal J_*=\mathcal J_{2e}$ is then the last
filtered submodule of $Q^+\subset Q$. Multiplication by $\widehat P$
is injective on $Q/\mathcal J_*$, since it is injective on $Q^-$
and on each remaining layer of $Q^+$. Hence
$\mathcal J_*\cap\widehat P Q=P\mathcal J_*$.
We may therefore count $Q/\mathcal J_*$ as above and add at most
the diagonal dimension of $\mathcal J_*/P\mathcal J_*$ modulo torsion,
since torsion maps to zero in $\overline Q$.

Fix $h$ sufficiently large and take a basis of $(\mathcal J_*)_{h,h}$.
These rows generate all later diagonal pieces. Indeed one can raise
each homogeneous generator to bidegree $(h,h)$ by monomials in
all possible ways. The monomials for each generator are units at
$(P)$ and have no common zero on $\Gamma$. By multilinearity the
new determinants thus have the same minimum $P$-order $m$ and,
after division by $P^m$, the same restricted gcd of degree $b_0$.
Choose $t$ rows whose determinant $f_0$ has order $m$.
They form a basis of $(\mathcal J_*)_{(P)}$ since all coordinates
given by Cramer's rule have nonnegative $P$-order.

In this basis the maximal minors of the reduced coordinate matrix
are the ratios of $(f/P^m)|_\Gamma$ to $(f_0/P^m)|_\Gamma$.
They belong to $\kappa(u)$ by equal bidegrees. Each $f$ has
bidegree $(t(h+e),t(h+e))$, so the primitive binary degree is
$2t(h+e)-2m-b_0$. The torsion-free quotient embeds in the generic
fiber. In degree $(b,b)$ its rows come from coefficients of
bidegree $(b-h,b-h)$, which on $\Gamma$ give all binary forms
of degree $l-2h$ since the two variable pairs are related by a
linear change. After removing a common Laurent factor we may use
polynomials in $u$ of degree at most $l-2h$. Lemma~\ref{lem:binarycost}
bounds the dimension by
\[
 t(l-2h+1)+2t(h+e)-2m-b_0=t(l+2e+1)-2m-b_0 .
\]
This proves \eqref{sharp:mid} with the deductions in \eqref{sharp:defA}.

\smallskip\noindent\emph{Restriction to $\Gamma$.}
We first record the rank over $R/(P)$. Each free shift of $R$
contributes $l+O(1)$ to $\partial_b Q$ and each torsion correction
above contributes $O(1)$. Thus the layer ranks give the coefficient
of $l$ in $\dim_\kappa(Q/\widehat P Q)_{b,b}$. This coefficient equals
$\rank_{R/(P)}\overline Q$, since a free shift of $R/(P)$ has diagonal
dimension $l+O(1)$ and torsion over $R/(P)$ contributes $O(1)$ by
the coprime-pair argument. Consequently
\[
 \rank_{R/(P)}\overline Q
 =N\tau-\sum_j(\tau-\lambda-b'_j)+\sum_i(r-\tau-a'_i)
 =t\,r+s\lambda-\epsilon .
\]

To obtain the kernel on the curve we start with the integral relations
\[
 K_Q\longrightarrow B_r^N\longrightarrow Q\longrightarrow0 .
\]
First reduce modulo $\widehat P$. Now $\pi=0$ and $B_r$ becomes the
direct sum of its $r$ positions over $R/(P)$. Invert $x_0,y_0$,
take bidegree $(0,0)$ and extend the coefficient ring
$\kappa[u,u^{-1}]$ to $\kappa(u)$, where $u=x_1/x_0$ and $y_1/y_0=\delta/u$.
These operations preserve right exactness. Monomial units identify
all shifts, so the resulting quotient is the degree-zero generic
fiber of $\overline Q$ and its kernel is the image of $K_Q$.
In particular we never restrict fractions from $\mathcal B_{(W)}$,
where $\widehat P$ was inverted.

Put $\Omega=x_0y_0W$. Identify the resulting rows in one block
with $L/\mathsf y^rL$ by
\[
 (A(\Omega),wx_0 B(\Omega))\longmapsto
 A(\mathsf y^2)+B(\mathsf y^2)\mathsf y
\]
with coefficients on the left. Right multiplication by $a,b$
sends $(A,B)$ to $(\Omega B,A)$ and $(\Omega(\delta/u)B,uA)$,
respectively. These are exactly the right actions of $\mathsf y$
and $u\mathsf y$. This verifies the rule for every block of
$\mathcal H$. Indeed monomials of signed degree zero or one can
be ordered with alternating $\xi,\upsilon$ starting with $\xi$,
hence arise from words in $a,b$. A denominator of degree zero
is paired with its star on the diagonal and is a unit modulo $w^r$
after scaling.

Let $\Lambda$ be the inverse image in $L^N$ of the kernel just
obtained. It contains $\mathsf y^r L^N$ and is a left $L$-module.
To see the latter, before restriction use
\[
 \mathcal Y(v_+,wv_-)=(Wv_-^*,wv_+^*).
\]
The paired form of the blocks makes $\mathcal Y$ commute with their
right actions. It raises weight by one, so it preserves
\eqref{sharp:admissible} and $K_Q$, taking degree $(i,j)$ to $(j-1,i)$.
On restricted rows of degree zero, $x_0\mathcal Y$ acts by
$(A,B)\mapsto(\Omega\,\iota(B),\iota(A))$, with $\iota$ acting
coefficientwise. This is left multiplication by $\mathsf y$.
Together with left scalars and the tail of order $r$, this gives
the assertion.

Write $c$ for colength in the standard $L$-lattice. We have
\[
 (\mathsf y^\lambda L^s)D_0\subseteq\Lambda,\qquad
 \Lambda S_0\subseteq\mathsf y^r L^t,\qquad
 c(\Lambda)=t\,r+s\lambda-\epsilon .
\]
Indeed inputs of weight at least $\lambda$ give relations through
$D$ since $\pi^e w^\lambda=0\bmod w^r$, and span all such inputs
after restriction. The second inclusion follows from $K_Q S=0$.
The last equality is the rank computation above.

\smallskip\noindent\emph{Comparison of colengths.}
Set $Y=\mathsf y^l\Lambda$, $I=YS_0$ and $R'=\{z\in L^s:zD_0\in Y\}$.
Since $D_0S_0=0$ and the ranks add to $N$, $\ker S_0$ is the
saturation of $L^sD_0$. For large $l$, Smith reduction gives
$\ker S_0\cap Y\subseteq L^sD_0$ since $Y\subseteq\mathsf y^lL^N$.
The map induced by $S_0$ on $L^N/Y$ has kernel
$\ker S_0/(\ker S_0\cap Y)$ and image $(L^NS_0)/I$.
In the kernel, the subquotient $L^sD_0/(\ker S_0\cap Y)$
is isomorphic to $L^s/R'$ and the remaining quotient has length
$\sum_j b_j^{\rm res}$. Using Lemma~\ref{ob:length} we get
\[
 \begin{aligned}
 c(Y)&=\Big(c(R')+\sum_j b_j^{\rm res}\Big)
       +\Big(c(I)-\sum_i a_i^{\rm res}\Big)\\
     &=c(R')+c(I)=Nl+t\,r+s\lambda-\epsilon .
 \end{aligned}
\]

Now $I\subseteq\mathsf y^{l+r} L^t$ and
$R'\supseteq\mathsf y^{l+\lambda} L^s$. If the orders of $I$ have
total excess $z\ge0$ over $l+r$, those of $R'$ have total deficit
$z+\epsilon$ below $l+\lambda$. By the projection bound in
Lemma~\ref{ob:length} and $F(d)-F(d-1)=d$, the sum of endpoint
colengths after intersection with $T^t,T^s$ is at least
\[
 tF(l+r)+sF(l+\lambda)+z(l+r+1)-(z+\epsilon)(l+\lambda).
\]

For the middle term we have an exact sequence of $\kappa$-spaces
\[
 0\longrightarrow T^N\cap Y\longrightarrow J^lT^N
 \longrightarrow\overline Q_{b,b}\longrightarrow0 .
\]
Indeed position $j$ of a degree-$(b,b)$ row before passage to
$\overline Q$ has coefficients of bidegree
$(b+\lceil j/2\rceil,b+\lfloor j/2\rfloor)$. Dividing the row by
$(x_0y_0)^b$ and using the degree-zero coordinates above gives precisely
\[
 u^{-b-\lfloor j/2\rfloor}\kappa[u]_{\le 2b+j}
 =u^{-\lfloor(l+j)/2\rfloor}\kappa[u]_{\le l+j},
 \qquad 0\le j<r .
\]
This is the coefficient space of $T$ in degree $l+j$. The identification
is injective on each position, a free shift of the domain $R/(P)$.
Thus the first $r$ positions starting at $l$ map onto $\overline Q_{b,b}$,
and torsion-freeness detects the kernel at the generic point.
The shift by $l$ is even, so no $\iota$ occurs and the kernel is
exactly $T^N\cap\mathsf y^l\Lambda$. The lower degrees contribute
$NF(l)$, giving the left side of \eqref{sharp:mid} as the middle colength.

As in Lemma~\ref{ob:length}, $S_0$ maps the middle quotient to the
target quotient with cokernel of dimension at most $n$. Its kernel
contains the source quotient via $D_0$ by the definition of $R'$.
Subtract \eqref{sharp:mid} from the endpoint bound and discard
$z(r+1-\lambda)\ge0$ to obtain
\[
 n\ge\sum_i F(l+\tau+a_i')+\sum_j F(l+\tau-b_j')
       -NF(l+\tau)-(l+\lambda)\epsilon+\mathcal A .
\]
Expansion of $F$ gives the stated inequality.
\end{proof}

\subsection{Determinants and the first truncation}

We will need determinant estimates only for $\tau=\beta$.
For an admissible row $z=(x',y')$ with $t,s$ pairs respectively, put
\[
 L_z=y'E^{-1},\qquad z^\circ=zS-\pi^e L_z Z=(x'-y'E^{-1}V)C .
\]
Use homogeneous lifts from the truncation. A change of lift has
weight at least $r$ and changes $L_z$ only at weights $\ge r-\beta$. At the generic point,
\eqref{sharp:admissible} gives $\omega(L_z)\ge0$ since
$\omega(E^{-1})=-\beta$. Thus $z^\circ$ agrees with $zS$ below
weight $2e$. For $\alpha+\beta\le j<r$, take $t$ homogeneous
admissible rows with $zS$ of weight at least $j$. Let $f,g$ be
the determinants of the weight-$j$ components of $zS,z^\circ$ in
the active positions (plus for even $j$, minus for odd $j$).
The filtration and maps are bigraded, so each homogeneous row
of $\mathcal J_j$ has such a homogeneous lift. Hence the gcd
of the $f$ is $Z_j$. Use tildes for an independent choice of rows.

\begin{lemma}\label{sharp:paired}
If $d_C=d_E$, then in $R$
\begin{equation}\label{sharp:pair}
 \frac{H_2}{H_1}g\widetilde g^*\ \text{is polynomial},\qquad
 f\widetilde f^*-\bar\eta\frac{H_2}{H_1}g\widetilde g^*\in(P^e).
\end{equation}
For $d_C\ge d_E$ and $\alpha+\beta\le j<2e$ we have
$\deg Z_j\ge e+d_C-d_E$.
\end{lemma}
\begin{proof}
For every ordinary $2t$ by $2N$ matrix $T_1$ over $\mathcal D_{\mathfrak m}$ one has
\begin{equation}\label{sharp:stack}
 \det(T_1 S)-\eta\det\binom{T_1}{D}\in(\pi^e).
\end{equation}
Over $\mathcal D_{(\pi)}$ both $C,E$ are invertible since their
residual ranks are full. Multiply the stack by
$[S,\binom0{E^{-1}}]$. Modulo $\pi^e$ the product is block upper
triangular with lower block $I$, and the multiplier has determinant
$\det C/\det E\equiv\eta$ by \eqref{ob:complement}. By primality
of $\pi$ the identity descends coefficientwise in the test entries
to $\mathcal D_{\mathfrak m}$. Hence it holds after scaling and
substituting integral rows, using the $w$-adic completion for lifts.

Form $T_1$ from the chosen rows followed by the opposite rows
of the independent test. For each block the latter operation sends
$(\widetilde v_+,w\widetilde v_-)$ to $(w\widetilde v_-^*,\widetilde v_+^*)$,
without the extra $w$ in $\mathcal Y$. Writing $T_1=[T_x,T_y]$,
the Schur complement of $E$ gives
\[
 \det\binom{T_1}{D}=\frac{\det E}{\det C}\det(T_1^\circ),
 \qquad T_1^\circ=(T_x-T_yE^{-1}V)C .
\]
The rows of $T_1^\circ$ are the corrected outputs. At weight
$2tj$ the two parities separate in $\det(T_1 S)$ and $\det(T_1^\circ)$
with the same sign. If $d_C=d_E$, the initial ratio is $H_2/H_1$.
To read these terms in mixed characteristic, let $\mathcal C$ be
the $w$-adic completion of $\mathcal B[w]/(w^2-W)$. Since $w$
is a nonzerodivisor and $\mathcal C/(w)=R$, we have
$\operatorname{gr}_w\mathcal C=R[\zeta]$ with $\zeta=\operatorname{in}_w(w)$.
Thus the integral stacked determinant has polynomial symbol,
giving the first assertion of \eqref{sharp:pair}. Both terms of
\eqref{sharp:stack} have order at least $2tj$. Their difference
is divisible by $\pi^e$, of symbol $\zeta^{2e}P^e$. Since the
graded ring is a domain, the class of the difference at weight
$2tj$ is zero or divisible by $P^e$. This proves the second assertion.

Below weight $2e$ we have $g=f$. For equal sums, substitution of
\eqref{sharp:H} now shows $H f\widetilde f^*/H_1$ polynomial. Minimizing independently gives $H_1\mid H Z_j Z_j^*$.
For $d_C>d_E$, take tests with nonzero determinants. The stacked
determinant has weight $2tj-2(d_C-d_E)$, below that of $\det(T_1S)$,
so its initial term must itself be divisible by $P^e$. This gives
$P^e H_1\mid H_2 Z_j Z_j^*$. Comparing degrees proves both bounds.
\end{proof}

Suppose towards a contradiction that $2n<2e^2+e$. Orient the complex
so $d_C\ge d_E\ge e$. To interchange ends take $(S^\natural,D^\natural)$
for $(D,S)$ and swap the middle blocks. Here $\natural$ transposes
the block array and applies the ordinary two by two adjugate to each
block. This anti-involution preserves orders and square determinants
(the expanded operation is conjugate to transpose), and induces
$u\mapsto\delta/u$, $\mathsf y\mapsto-\mathsf y$ on $L$.
It therefore interchanges the two lists and endpoint cokernels,
and replaces $\eta$ by $\eta^{-1}$. Inverse transpose and
permutations are birational in the generic parameters.

Take $\lambda=0$ and $\tau=\max(0,\min(\beta,2e-\alpha))$.
Then $\epsilon\ge0$ since either $\tau=0$ or $a_i'=a_i$.
For $\alpha\ge2e$ Lemma~\ref{sharp:lower} gives
$n\ge F(2e)$ by $a_1'=2e$ and $b'_j=0$, a contradiction.
Otherwise $a_i'=a_i$, $b_1'=\tau$. There are $2e-\alpha-\tau$
full-rank pieces, and if this number is positive then $\tau=\beta$.
By Lemmas~\ref{sharp:lower} and~\ref{sharp:paired},
\[
 n\ge e^2+\tfrac12\left((e-\alpha)^2+(e-\tau)^2+
             \sum_{i>1}a_i^2+\sum_{j>1}(b_j')^2\right)
             +(\tau+\tfrac12)\epsilon .
\]
Write $n=e^2+c$, $0\le2c<e$. For $e=2$ this contradicts oddness.
For $e\ge3$ we have $\sqrt{2c}\le\sqrt{e-1}<e/2$, so
$\tau\ge e-\sqrt{2c}>c$. Thus $\epsilon=0$, forcing
$d_C=d_E=d=e+k$, $k\ge0$, and $\tau=\beta$. Both maxima are
simple since they exceed $\sqrt{2c}$, which bounds every lower entry.

Reorient if necessary so that $\beta\ge\alpha$. Write
\[
 \mu=e-\alpha,\quad \nu=e-\beta,\quad h=\mu+\nu\ge0,\quad
 B=\tfrac12\left(\sum_i a_i^2+\sum_j b_j^2\right),\quad
 \sigma=n-B-eh\ge0 .
\]
The sums of the lower entries are $k+\mu,k+\nu$. Expanding gives
\begin{equation}\label{sharp:budget}
 k+\sigma+\frac{\mu(\mu+1)+\nu(\nu+1)}2+
 \sum_{i>1}\binom{a_i}2+\sum_{j>1}\binom{b_j}2=c .
\end{equation}
In particular \eqref{sharp:budget} implies
\begin{equation}\label{sharp:K}
 K_0:=d-\lfloor\beta/2\rfloor\le e-\sigma .
\end{equation}
For even $e$, $K_0=e/2+k+\lceil \nu/2\rceil$ and
$\nu(\nu+1)/2\ge\lceil \nu/2\rceil$, so the inequality is strict.
For odd $e$, $K_0=(e+1)/2+k+\lfloor \nu/2\rfloor$.
If $\nu<0$ the last term is negative, and if $\mu>0$ its triangular
number is positive. Since $\mu\ge \nu$ and $\mu+\nu\ge0$, equality
requires
\begin{equation}\label{sharp:equal}
 e=2a+1,\quad c=a,\quad \sigma=a-k,\qquad
        (a_i)=(b_j)=(e,1^k),
\end{equation}
where $1^k$ means $k$ entries equal to one.

\subsection{The last weight and its poles}

Now use $\lambda=1$, $\tau=\beta$. Only $b_1$ is shortened by
one, so $\epsilon=1$. In Lemma~\ref{sharp:lower} the loss
$\beta-\tfrac12$ in the squares exactly cancels the linear term,
giving $n\ge B+\mathcal A$. By Lemma~\ref{sharp:paired} the $h$ full-rank
pieces below $2e$ contribute at least $eh$. Hence
\begin{equation}\label{sharp:small}
                  2m+b_0\le\sigma .
\end{equation}
For an admissible row denote the weight-zero row of $L_z$ by $\ell_z$.
In \eqref{sharp:admissible}, $\ell$ now has positive weight. Therefore
$\ell_z$ lies in the row space of the active block of the
weight-$(-\beta)$ symbol of $E^{-1}$, of rank one by simplicity of
$\beta$. Indeed only the weight-$\beta$ part of the last $s$
pairs of $z'$ can contribute. Let $Q_0$ be the common pole divisor of the $\ell_z$, using
all homogeneous tests. Equivalently $Q_0$ is the least common
denominator up to constants.
\begin{lemma}\label{sharp:den}
We have $Q_0 Q_0^*\mid H_2$, and $Q_0$ divides a nonzero form of
bidegree $(d-\lfloor\beta/2\rfloor,d-\lceil\beta/2\rceil)$ or its
reverse. For the weight-$2e$ tests,
\begin{equation}\label{sharp:pert}
                      Q_0(g-f)\in(P^e)
\end{equation}
in $R$.
\end{lemma}
\begin{proof}
The adjugate gives $H_2$ as a common denominator on taking weight
$2d$ in $y'\operatorname{Adj}(E)$. This suffices at divisors where
at most one of $Q_0,Q_0^*$ has positive order, since $H_2$ is
star-invariant. At any other irreducible divisor choose a component
of $\ell_z$ of maximal pole order and independently a component of
$\ell_{\widetilde z}^*$ of maximal pole order for the opposite
test. Replace the corresponding plus and minus rows of the expanded
$E$ by $y'$ and the opposite of $\widetilde y'$, respectively.
After right multiplication by $E^{-1}$ all other rows are standard
basis rows. The two new rows have weight-zero terms in opposite
positions, so the remaining two by two determinant at weight zero
is the product of the selected components. Multiplying by $H_2$
gives a polynomial, the weight-$2d$ component of the modified
determinant. This proves $Q_0Q_0^*\mid H_2$ even at star-invariant
divisors.

All cofactors have weight at least $2d-\beta$, attained by one
omitting a minus row since the inverse has both paired leading
positions. Its initial form has the indicated bidegree by the
parities of the omitted row and column. Replace any plus row
of this minor by $y'$ restricted to its columns, and expand using
$y'=L_z E$. The omitted minus row has coefficient of positive
weight, so it contributes nothing at $2d-\beta$. Other retained
rows except the replaced one give repeated rows. Thus the chosen
cofactor symbol times each component of $\ell_z$ is regular,
proving the second assertion. Finally the weight-$2e$ correction
has rows $P^e\ell_z\bar Z$ in the active positions, with $\bar Z$
the constant part of $Z$. Its rank is at most one, so at most one
corrected row contributes in the determinant expansion. This gives
\eqref{sharp:pert}.
\end{proof}

By \eqref{sharp:small}, $2m+b_0\le\sigma$. Recall that $m$ is the
minimum order of $f$ along $P$ for weight $2e$. Put $q=\ord_P Q_0$.
Since $2q\le d=e+k$, $2m\le\sigma$ and $k+\sigma\le c<e/2$,
we have $e-q-m\ge(e-k-\sigma)/2>e/4$.
By \eqref{sharp:pert}, $g$ has the same minimum order $m$ at $P$,
attained on the same test. Pair this test with its own opposite in
\eqref{sharp:pair}. Since $2m<e$, the two $H_i$ have the same
order, say $2a_0$, at $P$. By \eqref{sharp:H} we obtain
\[
 Hff^*+\bar\eta H_2(ff^*-gg^*)/P^e\in H_1 R_{(P)}.
\]
The second term has order at least $2a_0+m-q$, so
$\ord_P H\ge2a_0-m-\max(m,q)$.

Away from $P$, form the gcd of the corrected determinants $g$,
allowing negative exponents for poles. Write it in lowest terms
as $L_0/Q$, both prime to $P$. The minima are attained separately
at each irreducible factor, since the denominators divide $Q_0$
and some $g$ is nonzero. Thus $Q\mid Q_0/P^q$, and
\eqref{sharp:pair} gives $\ord_F(L_0L_0^*)\ge
\ord_F H_1-\ord_F H_2$ at every irreducible $F\ne P$. Hence
\begin{equation}\label{sharp:divide}
             H_1/\gcd(H_1,H_2)\mid L_0 L_0^* .
\end{equation}
The gcd has order $2a_0$ at $P$ and away from $P$ divides $H$.
Its degree is at most $4a_0+2k-2\ord_P H$. Consequently
\begin{equation}\label{sharp:degree}
     \deg L_0\ge d-2a_0-k+\ord_P H\ge e-m-\max(m,q).
\end{equation}

Set $M=e-q-m>0$ and let $I\subset R$ be generated by the
$f/P^m$. We have $QI\subset(L_0,P^M)$. Indeed $Qg/P^m$ is
polynomial and divisible by $L_0$, while $Q(f-g)/P^m$ is
polynomial and divisible by $P^M$ by \eqref{sharp:pert}.

Count diagonal components in large equal bidegrees. For coprime
forms of bidegrees $(a,b),(c,d)$ the quotient has eventual
diagonal dimension $ad+bc$, by the two shifts used in
\eqref{eq:diag-difference}. The quotient by $(I,P)$ has eventual
diagonal dimension $b_0$. In fact on $\Gamma$ each bidegree
$(a,b)$ gives all binary forms of degree $a+b$, and after removing
the binary gcd the remaining forms generate every high degree by
coprimality. Filtering by $P$ bounds the corresponding dimension
for $(I,P^M)$ by $Mb_0$, also for any fixed shift. Put
$C'=R/(L_0,P^M)$. In the exact sequence
$0\to QC'\to C'\to C'/QC'\to0$, multiplication by $Q$ gives
a surjection from a shift of $R/(I,P^M)$ onto $QC'$ because
$QI\subseteq(L_0,P^M)$. Also $C'/QC'$ is a quotient of $R/(L_0,Q)$.
Thus $M\deg L_0\le Mb_0+L_0\cdot Q$, giving
\begin{equation}\label{sharp:intersect}
 M(\deg L_0-b_0)\le L_0\cdot Q\le(K_0-q)\deg L_0 .
\end{equation}
Here the dot denotes $ad+bc$, and the upper bound follows from
Lemma~\ref{sharp:den} since both components of $\operatorname{bideg}Q$
are at most $K_0-q$.

Hence $b_0\ge (e-m-K_0)\deg L_0/M\ge(\sigma-m)\deg L_0/M$.
If $q\ge m$, the fraction is at least one by \eqref{sharp:degree}.
If $q<m$, it is at least $(e-2m)/(e-m)$ and
\[
 (\sigma-m)\frac{e-2m}{e-m}-(\sigma-2m)=\frac{m(e-\sigma)}{e-m}>0 .
\]
Since $b_0\le\sigma-2m$, only $m=0$ and equality in \eqref{sharp:K}
and both parts of \eqref{sharp:intersect} remain possible. We are
therefore in \eqref{sharp:equal}. As $\beta=e$ is odd, one component
degree of $Q$ is at most $K_0-q-1$ by Lemma~\ref{sharp:den}.
Equality in the upper bound in \eqref{sharp:intersect} forces one component
degree of $L_0$ to be zero.

\subsection{Excluding equality}

The remaining case \eqref{sharp:equal} has $e=2a+1$ and
$n=e^2+a=M_e-2$. Since $n$ is odd, $a$ is even and $e\equiv1\bmod4$.
We first show that both residual lists still equal $(e,1^k)$.
Indeed each active block of the weight-one symbol uses only
the $x$-pair or only the $y$-pair. Both projections of $\Gamma$
are isomorphisms, so rank $k$ survives restriction. By the determinant comparison in Subsection~\ref{sec:pairedsymbols}, the sum of the orders
cannot decrease. Thus the last residual pivot has order at
least $e$ at each end. If either increases, both increase by
Lemma~\ref{ob:length}, giving $n\ge(e+1)^2+k$. In particular the
simultaneously minimal blocks satisfy $P\nmid H_1H_2$.
By \eqref{sharp:H} and \eqref{sharp:divide},
\begin{equation}\label{sharp:pure}
                 H_1\mid H L_0 L_0^*,\qquad
                 \operatorname{bideg}H=(k,k) .
\end{equation}
Here each of $L_0,L_0^*$ uses just one variable pair.

We have $s=t=k+1$. Work over the field before adjoining the
generic middle matrix, writing $S_{\rm old}$ for $S$ in that basis.
For $k=0$ the elimination is empty and the unique column
already has weight $e$. For $k>0$ permute rows and columns so that the upper left $k$ by $k$ block
$B_1$ has invertible weight-one symbol. This is possible by the
rank just proved and the pairing of the two positions. Write
\[
 S_{\rm old}=\begin{pmatrix}B_1&b\\ A&c'\end{pmatrix}.
\]
Subtract from the last column the first $k$ columns times
$B_1^{-1}b$ on the right. The resulting column
$\binom0{c'-AB_1^{-1}b}$ has weight exactly $e$. Indeed $B_1^{-1}$
has weight $-1$, so this operation and clearing $A$ on the left
are invertible over the valuation ring. The first block accounts
for the $k$ pivots of weight one, leaving one of weight $e$.

Use only the column operation. Form the $N$ by $t$ matrix $U_+$
of the upper right symbols in the new columns at their respective
weights $1,\ldots,1,e$. It has rank $t$ by the zero top
part and nonzero bottom symbol of the last column. Its maximal
minors have a common bidegree. Clear denominators and divide out
the gcd to obtain primitive Pl\"ucker coordinates $\Phi=(\Phi_I)$. At least
one coordinate survives on $\Gamma$, since $P$ cannot divide all.
Let $g_0$ be the common degree there after removing the binary gcd.
We claim
\begin{equation}\label{sharp:gain}
                 \deg\Phi\ge g_0\ge d-\sigma=K_0+k .
\end{equation}

Restriction gives the first inequality. The generic middle change
acts on minors by an invertible exterior power preserving both gcds. The transformed column space
is the graph of the plus weight-zero block of $UC^{-1}$. In fact
its top $t$ rows are invertible by genericity, and $U=(UC^{-1})C$
still holds after the same column operation on $U,C$.
Taking symbols column by column gives the assertion. Since some
$\Phi_I$ survives on $\Gamma$, the generic top coordinate survives
by independence of the parameters. Moreover
$U\operatorname{Adj}(C)=(UC^{-1})\det C$ has weight at least $2d$.
Thus the plus block of the degree-$2d$ part of this numerator
divided by $H_1$ gives the plus weight-zero block of $UC^{-1}$.
As $P\nmid H_1$, restriction gives precisely the constant term
$R_0$ of $U_0C_0^{-1}$ over $\kappa(u)$, where subscripts zero
denote residual matrices. The graph $\binom{I_t}{R_0}$ therefore
has primitive binary minors of degree $g_0$.

Repeat Lemma~\ref{ob:length} with a large odd cutoff $l$.
Modulo $J^{l-1}$ the image of $D_0$ has dimension at least
$\sum_j F(l-1-b_j)$. Lift a basis from that image using $D_0$.
Independently, pure degree $l-1$ rows $(x',y')$ with $x'+y'R_0=0$
are in the kernel modulo the target lattice
$(\mathsf y^l L^N)S_0=\mathsf y^l L^t C_0$. Indeed multiply by
$C_0^{-1}$ and use evenness of $l-1$. Their coefficients range over
$u^{-(l-1)/2}\kappa[u]_{\le l-1}$. Lemma~\ref{lem:binarycost}
applied to the graph bounds the image dimension by $tl+g_0$.
This yields at least $Nl-(tl+g_0)=sl-g_0$ further kernel
dimensions. These rows are independent of the earlier lifts
because they vanish modulo $J^{l-1}$. The endpoint comparison
of Lemma~\ref{ob:length} therefore gives
\[
 n\ge \sum_i F(l+a_i)-NF(l)+\sum_j F(l-1-b_j)+sl-g_0=B+d-g_0,
\]
using $F(l-b_j)-F(l-1-b_j)=l-b_j$ and $\sum_j b_j=d$.
Now $n=B+\sigma$ and \eqref{sharp:equal} give \eqref{sharp:gain}.

We also have the componentwise bound
\begin{equation}\label{sharp:bideg}
                 \operatorname{bideg}\Phi\le(K_0,K_0-1).
\end{equation}
In the ordinary expansion of $S_{\rm old}$ select any $t$ plus
rows $I$ and the first $k$ minus rows. A pair may contribute
both rows. Take both columns in each of the first $k$ pairs
and the last minus column. The column subtraction preserves
this minor because all $2k$ columns used in it are present.
At weight $2k+e$ each of the first $2k$ columns must contribute
weight one and the last weight $e$, all in off-diagonal positions.
Hence up to sign the coefficient is
\[
             \det(B_{1,+}^*)\det((U_+)_I),
\]
where $B_{1,+}$ is the invertible upper right symbol of $B_1$
(empty determinant one). These are polynomial symbols of the
original minors. Total weight $2k+e$ and one more plus row than
plus column give bidegree $(k+a+1,k+a)$. Removing
their gcd gives \eqref{sharp:bideg}.

\begin{proof}[Completion of the proof of Theorem~\ref{sharp:main}]
To contradict \eqref{sharp:pure}, let $T_1$ consist of the first
$t$ rows of the generic middle matrix acting on $S_{\rm old}$.
Let $\kappa_0$ be the ground field of $\Phi$ with the remaining rows
adjoined, so the entries of $T_1$ are independent over $\kappa_0$.
Consider
\[
 \Phi_{T_1}=\sum_{|I|=t}\det((T_1)_I)\Phi_I\in \kappa_0[x_0,x_1,y_0,y_1][T_1].
\]
Over $\kappa_0(x_0,x_1,y_0,y_1)$ this is proportional to $\det(T_1U_+)$.
Since $U_+$ has full column rank, completing its columns to a
basis makes this a generic determinant by a linear change of
variables in $T_1$. It is irreducible. Indeed the singular matrices
over an algebraic closure are the image of matrix multiplication
with inner dimension $t-1$, hence form an irreducible variety,
and linearity in each entry excludes a proper power.
Distinct minors of $T_1$ have disjoint monomial supports. Thus
the content in $T_1$ is the gcd of the $\Phi_I$, which is one.
Gauss's lemma gives irreducibility in the displayed ring.
Localizing in the parameters preserves it in
$\kappa_0(T_1)[x_0,x_1,y_0,y_1]$ since \eqref{sharp:gain} gives positive
degree in the variable pairs.
The same column subtraction on $C$ gives, by oddness of the leading weights,
\[
      H_1=(-1)^t\det(T_1 U_+)\det(T_1 U_+)^* .
\]
Thus $H_1$ is $\Phi_{T_1}\Phi_{T_1}^*$ times a rational factor
independent of $T_1$. Before localization $H_1$ is polynomial and
the denominator cannot contain $\Phi_{T_1}$ of positive $T_1$-degree.
Hence $\Phi_{T_1}\mid H_1$ before and after localization.

Since $K_0+k>2k$, \eqref{sharp:pure} forces $\Phi_{T_1}$ to use
only one variable pair. By \eqref{sharp:gain} and
\eqref{sharp:bideg} this requires $k=0$ and bidegree $(a+1,0)$.
In the generic coordinates let $f_1,f_2$ be the upper weight-$e$
symbols of $S$ and $(-h_2,h_1)$ those of $D$. Since $t=k+1=1$, the pair $(f_1,f_2)$
spans the transformed line. It has bidegree $(a+1,a)$, so its
gcd has bidegree $(0,a)$ with $a\ge1$.
The weight-$2e$ part of $DS=\pi^e Z$, using the opposite position
and oddness of $e$, gives
\[
                      f_1h_2^*-f_2h_1^*=\text{const.}\, P^e .
\]
The common factor forces this expression to vanish since $P$ is
irreducible. Consequently the nonzero pair $(h_1^*,h_2^*)$ is a
polynomial multiple of the primitive pair for $(f_1,f_2)$ by
coprimality. This is impossible since the former has $x$-degree
$a$ and the latter has $x$-degree $a+1$. This excludes the last
possibility and proves the theorem.
\end{proof}

\subsection{Proofs of the main results}\label{sec:end}

\begin{proof}[Proof of Theorem~\ref{univ:classification}]
Suppose $U_n(\ba)$ holds. Reduction gives surjectivity modulo every
$M\ge2$. Representing $J_n$ modulo each prime forces \textup{(A)}
by \cite[proof of Proposition~2.1]{LZEven}. Without \textup{(B)} a binary
form would be surjective modulo four, contrary to \cite[Corollary~6.1]{LZFour}.

For odd $n$ and each exceptional $p$ with unit indices $i,j$,
represent $a_i pI_n$ modulo $p^{e_p}$. Dividing by $a_i$ gives
$X_i^2+tX_j^2\equiv pI_n\bmod p^{e_p}$ with $t=a_j/a_i$.
Both $-t=-a_i a_j/a_i^2$ and $-1/t$ are nonsquares modulo $p$.
For $e_p\ge2$ lift the entries of $X_i,X_j$ arbitrarily to $\Z_p$.
Their norm is $pI_n+p^{e_p}E$ for some $E\in M_n(\Z_p)$, so
Theorem~\ref{sharp:main} with $\pi=p$, $\rho=1$ gives
$2n\ge2e_p^2+e_p$. This also holds for $e_p=1$.
Hence $e_p<r_n$ by \eqref{main:threshold}, proving \textup{(C)}.

Conversely, assume \textup{(A)} and \textup{(B)}. For even $n$ apply
\cite[Theorem~1.1]{LZEven}. For odd $n$ assume also \textup{(C)}.
Fix a target $A\in M_n(\Z)$. The triple $(a,b,c)$ of
Corollary~\ref{cor:reduction} preserves \textup{(C)}.
For odd $p\mid abc$ take $e=v_p(abc)$ and the integer weights $u,v$ in
\eqref{eq:binary-weights}. Lemma~\ref{local:easy} gives \eqref{eq:controlled}
unless $e\ge2$, $\bar A=0$ and $-uv$ is nonsquare. Then $p$ is exceptional
for the triple with $e_p=e$, so \textup{(C)} and \eqref{main:threshold}
give $n\ge M_e$. Since $-v/u=-uv/u^2$ is nonsquare, apply
Proposition~\ref{high} with $t=v/u$ and target $A/u$ over $\Z_p$.
Multiplying by $u$ gives \eqref{eq:controlled} with the same $X,Y,S$.
Proposition~\ref{local-reduction} gives an integral representation by the triple,
hence by $Q_{\ba}$ via the substitution.
\end{proof}

\begin{proof}[Proof of Corollary~\ref{cor:least-odd}]
For odd $n\ge3$ we have $r_n\ge2$. By Theorem~\ref{univ:classification}
and the equivalent form of \textup{(C)}, $U_n(\ba)$ holds exactly when
$e_*<r_n$. By \eqref{main:threshold} this means $n\ge M_{e_*}$.
Writing $n=2k+1$, we need
$4k\ge2e_*^2+e_*-2$. The least such $k$ is
$\lceil(2e_*^2+e_*-2)/4\rceil\ge1$, giving the formula. In particular,
if there are no exceptional primes then $e_*=1$ and $N_{\mathrm{odd}}(\ba)=3$.
\end{proof}

\begin{proof}[Proof of Corollary~\ref{cor:local-global}]
Reduction gives \textup{(i)} $\Rightarrow$ \textup{(iii)}.
Under \textup{(iii)}, represent the target modulo $p^{v_p(M)}$ for
each prime $p\mid M$, where $M\ge2$. The Chinese remainder theorem
applied entrywise to each $X_i$ gives \textup{(ii)}.
The necessity proof of Theorem~\ref{univ:classification}
uses only surjectivity modulo primes, modulo $4$ and, for odd $n$, modulo
$p^{e_p}$ at exceptional primes. Thus \textup{(ii)} gives the required
coefficient conditions, and sufficiency gives \textup{(i)}.
\end{proof}

\section*{Use of generative AI}
A generative AI tool was used in a supporting role for editing the exposition, proofreading, LATEX preparation, and consistency checks of the arguments, calculations, and references. The authors take full responsibility for the content and correctness of this work.

\end{document}